\documentclass[12pt,a4paper]{amsart}
\usepackage{graphicx}
\usepackage{amsmath}
\usepackage{tikz-cd} 
\usepackage{amsthm}
\usepackage{amssymb}
\usepackage{faktor}
\usepackage{color,soul}
\usepackage{mathtools}
\usepackage{mathrsfs}
\usepackage {latexsym}
\usepackage{hyperref}
\usepackage{epsfig}
 \usepackage{multirow} 
\usetikzlibrary{arrows}
\usepackage{tikz}
\usetikzlibrary{backgrounds}
\usetikzlibrary{arrows}
\usetikzlibrary{shapes,shapes.geometric,shapes.misc}

\tikzstyle{tikzfig}=[baseline=-0.25em,scale=0.5]

\pgfkeys{/tikz/tikzit fill/.initial=0}
\pgfkeys{/tikz/tikzit draw/.initial=0}
\pgfkeys{/tikz/tikzit shape/.initial=0}
\pgfkeys{/tikz/tikzit category/.initial=0}

\pgfdeclarelayer{edgelayer}
\pgfdeclarelayer{nodelayer}
\pgfsetlayers{background,edgelayer,nodelayer,main}

\tikzstyle{none}=[inner sep=0mm]

\newcommand{\tikzfig}[1]{%
{\tikzstyle{every picture}=[tikzfig]
\IfFileExists{#1.tikz}
  {\input{#1.tikz}}
  {%
    \IfFileExists{./figures/#1.tikz}
      {\input{./figures/#1.tikz}}
      {\tikz[baseline=-0.5em]{\node[draw=red,font=\color{red},fill=red!10!white] {\textit{#1}};}}%
  }}%
}

\tikzstyle{every loop}=[]
\tikzstyle{new style 0}=[fill=white, draw=black, shape=circle]

\hypersetup{
    colorlinks=true,       
    linkcolor=blue,        
    citecolor=blue,        
    urlcolor=blue,         
}

\newtheorem{thm}{{Theorem}}[section]
\newtheorem{lemma}[thm]{{Lemma}}

\theoremstyle{definition}
\newtheorem{defn}[thm]{{Definition}}
\numberwithin{equation}{subsection}

\newtheorem{remark}[thm]{Remark}

\usepackage[all,cmtip]{xy}
\usepackage{graphicx} 
 \usepackage{multirow}
 \usepackage{amssymb}
 \usepackage{orcidlink}

\makeatletter
\def\moverlay{\mathpalette\mov@rlay}
\def\mov@rlay#1#2{\leavevmode\vtop{%
   \baselineskip\z@skip \lineskiplimit-\maxdimen
   \ialign{\hfil$\m@th#1##$\hfil\cr#2\crcr}}}
\newcommand{\charfusion}[3][\mathord]{
    #1{\ifx#1\mathop\vphantom{#2}\fi
        \mathpalette\mov@rlay{#2\cr#3}
      }
    \ifx#1\mathop\expandafter\displaylimits\fi}
\makeatother

\newcommand{\diag}{\operatorname{Diag}}
\newcommand{\Aut}{\operatorname{Aut}}
\newcommand{\Inn}{\operatorname{Inn}}

\newcommand{\T}{\operatorname{T}}
\newcommand{\s}{\operatorname{S}}
\newcommand{\Z}{\operatorname{Z}}
\newcommand{\p}{\operatorname{P}}
\newcommand{\C}{\operatorname{C}}
\newcommand{\id}{\mathrm{id}}
\newcommand{\odd}{\mathrm{odd}}
\newcommand{\even}{\mathrm{even}}
\newcommand{\N}{\operatorname{N}}
\newcommand{\Pair}{\operatorname{Pair}}
\newcommand{\Rpair}{\operatorname{RPair}}
\newcommand{\D}{\operatorname{D}}

\usepackage[hmargin=2.5cm,vmargin=2.5cm]{geometry}

\title{Automorphisms of rank four Coxeter groups}

\author{Arijit Mahato$^{\orcidlink{0009-0005-4700-5612}}$, Tushar Kanta Naik$^{\orcidlink{0000-0002-3244-2933}}$, A Rameswar Patro$^{\orcidlink{0009-0007-5944-721X}}$}


\begin{document}
\begin{abstract}
In this paper, we study the automorphisms of Coxeter groups of rank $4$ by analyzing their Coxeter diagrams. Except for the path, square, paw, and diamond diagrams, the rest of the cases are either straightforward or already known. For the path diagram, the automorphism group is generated by inner automorphisms, diagram automorphisms, transvections, and partial conjugations. The square diagram is strongly rigid, and its automorphism group is the product of the inner and diagram automorphisms. For the paw and diamond diagrams, the Coxeter group decomposes as an amalgamated free product, and we use this splitting to determine the automorphism group. Our method rests on classifying the automorphisms that stabilize a proper standard parabolic subgroup.
\end{abstract}

\maketitle

\section{Introduction}\label{Introduction}

The study of automorphisms of Coxeter groups has a long and rich history. It began with the early work of James \cite{Ja-88} and Tits \cite{Ti-88} for {right-angled} Coxeter groups. Later, M\"uhlherr continued this line of work for right-angled Coxeter groups by determining a precise group presentation for the group of involution-class-preserving automorphisms, also known as the group of special automorphisms (see \cite{Mu-96, Mu-98}). Castella \cite{Ca-06} studied the non-special automorphisms for a subclass of right-angled Coxeter groups. Bahls extended the study of automorphisms by considering a certain class of large-type even Coxeter groups (see \cite{Ba-02}), obtaining structural results that closely resemble those established previously for right-angled Coxeter groups. M\"uhlherr provided a concise survey of the early developments in the study of automorphisms of the Coxeter groups in \cite{Mu-06}. The survey also discussed non-reflection-preserving automorphisms, known as $s$-transvections, and canonical automorphisms arising in graph products of Coxeter groups, referred to as $J$-local automorphisms. Ryan \cite{Ry-07} determined that rigid odd Coxeter groups have trivial automorphisms (inner-by-diagram). Franzsen \cite{Fr-01} determined the automorphisms of finite, affine, and hyperbolic (as defined in Bourbaki \cite{Bo-02}) Coxeter groups. 

Subsequently, this study was extended to a substantially broader class: the irreducible infinite Coxeter systems with no infinite labels ($2$-spherical) are strongly rigid \cite{CM-07, FHM-06}. Consequently, every automorphism of such a group can be expressed as a product of inner and diagram automorphisms. The study of the parabolic-preserving automorphisms of arbitrary Coxeter groups is concluded in \cite{CM-13}. The automorphisms of odd Coxeter groups attaining a star diagram are explicitly described in \cite{NS-21}. More recently, in a general framework, the authors investigated the automorphisms of all star-shaped Coxeter groups (see \cite{MNP-26}).

Although automorphisms have been studied for various classes of Coxeter groups, a systematic rank-by-rank approach has only been carried out up to rank $3$. The Coxeter group of rank $1$ is simply $\mathbb{Z}_2$. The rank $2$ Coxeter groups are precisely the dihedral groups, and their automorphisms are well explored in the literature. Meanwhile, automorphisms of rank $3$ Coxeter groups were treated by Franzsen and Howlett \cite{Fr-02, FH-01}. With these lower-rank cases already understood, rank $4$ is the natural next step to investigate. In this paper, we classify the automorphisms of rank $4$ Coxeter groups.

\smallskip

 \textbf{Basic Definitions.} A group $W$ is called a {\it Coxeter group} if it possesses a presentation of the form $W = \langle S\mid (ss')^{m(s,s')}; s,s'\in S\rangle,$ where $m(s,s')=m(s',s)\in \mathbb{N}\cup \{\infty\}$ and $m(s,s')=1$ if and only if $s=s'$. The pair $(W, S)$ is known as a {\it Coxeter system}. The cardinality of $S$ is called the {\it rank} of the Coxeter system $(W, S).$ For brevity, we refer to a Coxeter group admitting a rank $n$ Coxeter system as a rank $n$ Coxeter group. For a pair $s,s'\in S$, the entries $m(s,s')$ are called {\it labels} of the Coxeter system $(W, S)$. 
 
 By virtue of the Tits representation, every Coxeter group admits a faithful linear representation in which its generators act as reflection maps. Hence, the generators and, in general, their conjugates are called {\it reflections}. For any subset $I\subseteq S$, the subgroup $W_{I}=\langle I\rangle$ of $W$ is called a {\it standard parabolic subgroup} and a conjugate of a standard parabolic subgroup is called a {\it parabolic subgroup} of $W$. For $i \ne j$, we write $W_{i,j}$ for the rank 2 parabolic subgroup generated by $s_i$ and $s_j$. When $m(s_i,s_j) < \infty$, the group $W_{i,j}$ is finite, and its longest element is the alternating product $\Delta_{i,j}:= s_i s_j s_i \cdots $ ({\small $m(s_i,s_j)$ factors}). More generally, $\Delta_W$ denotes the longest element of the finite Coxeter group $W$.

  The {\it Coxeter graph} $\Gamma_{(W, S)}$ has vertex set $S$, where two distinct vertices $s_i, s_j$ are joined by an edge if and only if $m(s_i,s_j) \ge 3$ and the edge $\{s_i,s_j\}$ is labeled by $m(s_{i},s_{j})$ if the label $m(s_i,s_j)\ge 4$. A Coxeter system ${(W,S)}$ is called {\it irreducible}, if the Coxeter graph $\Gamma_{(W, S)}$ is connected; otherwise, it is called {\it reducible}. A Coxeter group corresponding to a reducible system can be decomposed as a direct product of the parabolic subgroups associated with the respective connected components. The {\it finite diagram} $\mathcal{V}_{(W,S)}$ associated to the Coxeter system $(W,S)$ is an undirected labeled graph where the vertex set is $S$. An edge between two vertices $s$ and $s'$ is assigned if and only if $2\leq m(s,s')<\infty$ and, further, the edge $\{s,s'\}$ is labeled if $m(s,s')\geq 3$. If the finite diagram $\mathcal{V}_{(W, S)}$ is not connected, then the Coxeter group $W$ is decomposed as a free product of the parabolic subgroups associated with the respective connected components. The group $W$ is called {\it 2-spherical} if its finite diagram is a complete graph. There is a natural one-to-one correspondence between the Coxeter graphs and finite diagrams for a given Coxeter system. Every symmetry of the finite diagram (or, equivalently, of the Coxeter graph) induces an automorphism of the corresponding Coxeter group $W$. Such automorphisms are referred to as {\it diagram automorphisms} of $W$ and the group formed by these automorphisms is denoted by $\diag(W)$. For $s\in S$, define $\diag_{s}(W):=\{\gamma\in \diag(W)\mid \gamma(s)=s\}$ to the group of diagram automorphisms of $W$ that fixes the generator $s$. Particularly, for $i\neq j$, $\gamma_{ij}$ denotes the diagram automorphism that interchanges the generators $s_i$ and $s_j$ while fixing the remaining generators.

The Coxeter group $W$ is called {\it rigid} if any two Coxeter graphs (or finite diagrams) representing $W$ are isomorphic. Moreover, $W$ is called {\it strongly rigid} if any two (Coxeter) generating sets are conjugate. A slightly weaker version is {\it strong reflection rigidity}: if any generating set $S'\subset S^W$ is conjugate to $S$. Let $I\subset S$. Define $I^\perp:=\{s'\in S \mid m(s,s')=2 \text{ for all } s\in I\}$ and $I^\infty:=\{s'\in S \mid m(s,s')=\infty \text{ for all } s\in I\}$. For subsets $I,J\subset S$, the pair $(I,J)$ is called a {\it twist} of the system $(W,S)$ if $(\langle I\rangle, I)$ is a finite irreducible subsystem and $J\subseteq S\setminus (I\cup I^\perp)$ is such that $K=S\setminus (I\cup I^\perp\cup J)\subseteq J^\infty$. The twist is called {\it proper} if $J$ and $K$ are both non-empty. The system $(W, S)$ is {\it twist rigid} if there are no proper twists of $(W, S)$.
\smallskip

\textbf{Organization of the paper.} In this paper, we study the automorphisms of rank $4$ Coxeter groups by analyzing their finite diagrams case by case. In Section~\ref{Set-up}, we recall preliminary results on Coxeter groups and their automorphisms, and discard the diagrams whose automorphism groups are already known in the literature or straightforward to compute (such as those admitting direct or free product decompositions of parabolic subgroups). This reduces our study to four core cases: the path, square, paw, and diamond diagrams.
We deal with the path and square diagrams in Sections~\ref{Path Diagram} and~\ref{Square Diagram}, respectively. In Section~\ref{Paw and Diamond}, we study the automorphisms of the paw and diamond diagrams together, exploiting the fact that both decompose as amalgamated free products of parabolic subgroups. To support this analysis, in Appendix \ref{Stabilizing automorphisms}, we describe the automorphisms of rank 2 and rank 3 Coxeter groups that stabilize their proper parabolic subgroups.
\smallskip
 
 \textbf{Notations.} We use the following notation throughout the paper. The center of a group $G$ is denoted by $\Z(G)$, and for a positive integer $k$, the direct product of $k$ copies of $G$ is denoted by $G^k$. For elements $x,y\in G,$ the conjugate of $x$ by $y$ is denoted as $x^y:=yxy^{-1}$, and the conjugacy class of $x$ in $G$ is denoted by $x^G$. More generally, for a subset $X\subset G$, the collection of conjugacy classes of elements of $X$ is denoted by $X^G$. The centralizer of $x$ in $G$ is denoted by $\C_G(x)$. Analogously, for a subgroup $H\leq G$ and an element $g\in G$, the conjugate of $H$ by $g$, is denoted by $H^g:= gHg^{-1}$. The normalizer of $H$ in $G$ is denoted by $\N_G(H)$.  
 
 By $\Aut(G)$ and $\Inn(G)$, we denote the group of automorphisms and inner automorphisms of $G$, respectively. The group of all automorphisms of $G$ that set-wise stabilize the subgroup $H$ is denoted by $\Aut_H(G)$. The group of all inner automorphisms of $G$ by conjugation by elements of $H$ is denoted by $\Inn_H(G)$. Given an element $g\in G$, let $\hat g$ denote the inner automorphism of $G$ by conjugation by $g$.
 
 Let $\mathbb{Z}_n$, $\mathbb{Z}_n^\times$, $\D_{2n}$ and $\s_n$ denote the cyclic group of order $n$, the group of integers modulo $n$ that are coprime to $n$, the group symmetries of a regular $n$-gon (dihedral group), and the symmetric group on $n\geq 2$ symbols, respectively.

\section{Preliminaries \& Reduction}\label{Set-up}

\subsection{Preliminary results}
We first recall some standard results on involutions, centralizers, and conjugacy classes of reflections for an arbitrary Coxeter system $(W, S)$.

\begin{lemma}\cite[Theorem A(a)]{Ri-82}\label{involutions of Coxeter groups}
    If $w\in W$ is an involution, then $w$ is conjugate to the longest element $\Delta_I$ of some finite parabolic subgroup $W_I$ $(I \subset S)$. Furthermore, $\Delta_I \in \Z(W_I)$.
\end{lemma}

\begin{lemma}\cite[Theorem 3.6]{Ba-05} \label{centralizers of the generators}
For any $s\in S$, the centralizer $\C_W(s)$ is generated by $A\cup B\cup \{s\},$ where 
\begin{align*}
        A&=\bigg\{\Delta_{s_kt}^{\prod_{i=1}^{k}\Delta_{s_{i-1}s_i}}~|~t,s_i\in S,~s_0=s;~m(s_k,t)=\even;~m(s_{i-1},s_i)=\odd \bigg\},\\
        B &=\bigg\{\prod_{i=1}^{k}\Delta_{s_{i-1}s_i}~|~s_i\in S,~s_0=s_k=s;~m(s_{i-1},s_i)=\odd \bigg\}. 
    \end{align*}
\end{lemma}

\begin{lemma}\cite[Proposition 3, $\S1 .3$]{Bo-02}\label{conjugacy lemma through odd graphs}
    Let $s,s'\in S$. Then $s$ is conjugate to $s'$ in $W$ if and only if there is a sequence of generators $s=s_0, s_1,\ldots,s_k=s'$ such that the label $m(s_{i-1},s_i)$ is odd for each $i\in \{1,\ldots ,k\}$.
\end{lemma}

We now assume $W$ to be infinite.

\begin{lemma} \cite[Lemma 2.14 and 2.16]{Fr-01}\label{center of infinite Coxeter group and inner and diagram automorphism intersect trivially}
    If $W$ is irreducible, then $\Inn(W)\cap \diag(W)=1$ and $\Z(W)=1$. 
\end{lemma}
 
\begin{lemma}\cite[Ex.2d, p.130]{Bo-02}\label{maximal finite is maximal parabolic}
Every finite subgroup of $W$ is contained in some finite parabolic subgroup of $W$.
\end{lemma}

\begin{lemma}\cite[Lemma 11]{FH-01}\label{maximals are not conjugate}
    Let $W_I$ be a maximal finite standard parabolic subgroup. Then $W_I$ is not conjugate to a subgroup of any other finite standard parabolic subgroup. 
\end{lemma}

\begin{lemma} \cite[Corollary 12]{FH-01}\label{maximal parabolic is maximal finite}
    All maximal finite standard parabolic subgroups of $W$ are maximal finite subgroups of $W$. 
\end{lemma}

\begin{lemma}\cite[Lemma 1.6]{Fr-02}\label{intersection of maximal finite subgroups}
    Let $r$ be a reflection of $W$ such that $\langle r \rangle$ can be written as an intersection of some maximal finite subgroups. Then the image of $r$ under any automorphism of $W$ is again a reflection. 
\end{lemma}

\subsection{Automorphisms of Amalgams} Next, we review some definitions and results on automorphisms of amalgamated free products from \cite{KPS-84}.

\begin{defn}\cite[p.329]{KPS-84}
    The subgroup $H$ of a group $G$ is called {\it conjugate maximal} in $G$ if $gHg^{-1}\leq H$ implies $gHg^{-1}=H$ for any element $g\in G$.
\end{defn}

\begin{defn}\label{the * condition}
A group $G$ is said to satisfy the {\it $(\ast)$ condition} if it can be expressed as an amalgamated free product $G = A *_C B$ over a proper subgroup $C = A \cap B$ of both $A$ and $B$ such that $C$ is conjugate maximal in $G$.
\end{defn}

\begin{defn}
   Let $G=A\ast_C B$ be a group satisfying the $(\ast)$ condition.
    \begin{enumerate}
        \item[(i)] An automorphism $\phi$ of $G$ is said to be {\it pairing automorphism} if $\phi(A) = A$ and $\phi(B) = B$.  
        \item[(ii)] An automorphism $\psi$ of $G$ is said to be {\it reverse pairing automorphism} of $G$ if $\psi(A) = B$ and $\psi(B) = A$. 
        \item[(iii)] By $\Pair(G) \leq \Aut(G)$ we denote the subgroup of all pairing automorphisms of $G$, and by $\Rpair(G) \leq \Aut(G)$ we denote the subgroup of all pairing and reverse pairing automorphisms of $G$.
    \end{enumerate}
\end{defn}

By the universal property of amalgamated free products, a pair of automorphisms $(\mu, \nu) \in \Aut(A) \times \Aut(B)$ extends uniquely to an automorphism of $G$ if and only if $\mu$ and $\nu$ preserve $C = A \cap B$ set-wise and agree on $C$. To describe $\Pair(G)$ precisely, consider the subgroups $\Aut_C(A)$ and $\Aut_C(B)$ of all automorphisms of $A$ and $B$, respectively, that leave $C$ invariant (set-wise). Then the natural restriction maps
\begin{align*}
    r_A : \Aut_C(A) &\to \Aut(C),\quad r_A(\mu) = \mu|_C, \\
    r_B : \Aut_C(B) &\to \Aut(C),\quad r_B(\nu) = \nu|_C
\end{align*}
are well-defined.

\begin{lemma}\cite[Lemma 3]{KPS-84}\label{structure of pair automorphisms}
    Let $G$ be a group satisfying the $(\ast)$ condition. Then the group $\Pair(G)$ of pairing automorphism is the fibre product $\Aut_C(A)\times_{\Aut(C)} \Aut_C(B)$  of $\Aut_C(A)$ and $\Aut_C(B)$ over $\Aut(C)$, i.e., $$\Pair(G)=\{(\mu,\nu)\in \Aut_C(A)\times\Aut_C(B)\mid r_A(\mu)=r_B(\nu)\}.$$ Furthermore, we have $$\Inn(G)\cap \Pair(G)=\Inn_C(G).$$
\end{lemma}

We now turn to the structure of $\Rpair(G)$. Since $C = A \cap B$, every automorphism in $\Rpair(G)$ maps $C$ onto itself. In particular, if $\psi \in \Rpair(G)$ is a reverse pairing automorphism, it swaps $A$ and $B$ and therefore restricts to an isomorphism $\psi\vert{}_A : A \to B$ that keeps $C$ invariant. Conversely, any isomorphism $\theta : A \to B$ satisfying $\theta(C) = C$ extends uniquely to an order-$2$ reverse pairing automorphism $\tilde{\theta}$ of $G$ defined by $\tilde{\theta}\vert{}_A = \theta$ and $\tilde{\theta}\vert{}_B = \theta^{-1}$. Consequently, reverse pairing automorphisms exist if and only if there exists an isomorphism $\theta : A \to B$ with $\theta(C) = C$.

\begin{lemma}\cite[Theorem 1]{KPS-84}\label{structures of Rpair automorphisms}
    Let $G$ satisfy the $(\ast)$ condition. Then $$\Rpair(G) = \Pair(G),$$ if the factors are not isomorphic, i.e., $A \not\cong B$. Otherwise, if $A \cong B$, let $\theta: A \to B$ be an isomorphism that keeps $C$ invariant. Then $\theta$ induces an order $2$ automorphism of $G$ by permuting the factors $A$ and $B$. Consequently, we have $$\Rpair(G) = \Pair(G) \rtimes \langle \theta \rangle \cong \Pair(G) \rtimes \mathbb{Z}_2.$$      
\end{lemma}

The following result is a direct consequence of Theorem $1$ and Corollary (p.337) of \cite{KPS-84}. 

\begin{lemma}\label{automorphisms of amalgams}
    Let the group $G$ satisfy the $(\ast)$ condition. Assume that the factors $A$ and $B$ are indecomposable and have no infinite cyclic quotient group. Then $\Aut(G)=\Inn(G)\Rpair(G)$.
\end{lemma}

The following result provides a sufficient condition for a Coxeter group to be indecomposable as an amalgamated free product.

\begin{lemma}\cite[Ex.3, p.66]{Se-80}\label{property FA}
    Let $G$ be a Coxeter group whose associated finite diagram is a complete graph. Then $G$ does not decompose as a proper amalgamated free product, nor does it have $\mathbb{Z}$ as a quotient group.
\end{lemma}

\subsection{Reduction}
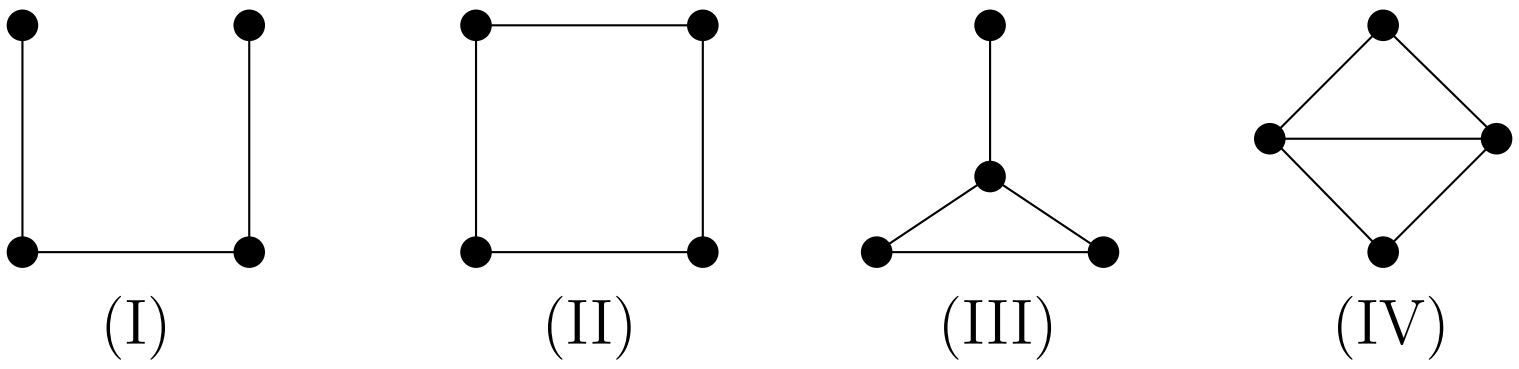
\begin{figure}[ht]
    \centering
 \begin{tikzpicture}
	\begin{pgfonlayer}{nodelayer}
		\node [style=new style 0, color=black,scale=0.5] (20) at (0.25+3, 1.75) {};
		\node [style=new style 0, color=black,scale=0.5] (21) at (0.25+3, 0.25) {};
		\node [style=new style 0, color=black,scale=0.5] (22) at (1.75+3, 0.25) {};
		\node [style=new style 0, color=black,scale=0.5] (23) at (1.75+3, 1.75) {};
		\node [style=new style 0, color=black,scale=0.5] (28) at (6.25, 1.75) {};
		\node [style=new style 0, color=black,scale=0.5] (29) at (6.25, 0.25) {};
		\node [style=new style 0, color=black,scale=0.5] (30) at (7.75, 0.25) {};
		\node [style=new style 0, color=black,scale=0.5] (31) at (7.75, 1.75) {};
		\node [style=new style 0, color=black,scale=0.5] (32) at (10-0.35, 0.75) {};
		\node [style=new style 0, color=black,scale=0.5] (33) at (9.25-0.35, 0.25) {};
		\node [style=new style 0, color=black,scale=0.5] (34) at (10.75-0.35, 0.25) {};
		\node [style=new style 0, color=black,scale=0.5] (35) at (10-0.35, 1.75) {};
		\node [style=new style 0, color=black,scale=0.5] (36) at (13-0.75, 1.75) {};
		\node [style=new style 0, color=black,scale=0.5] (37) at (12.25-0.75, 1) {};
		\node [style=new style 0, color=black,scale=0.5] (38) at (13-0.75, 0.25) {};
		\node [style=new style 0, color=black,scale=0.5] (39) at (13.75-0.75, 1) {}; 
        \node [style=none] (16) at (4, -0.25) {(I)};
        \node [style=none] (16) at (7, -0.25) {(II)};
        \node [style=none] (16) at (9.7, -0.25) {(III)};
        \node [style=none] (16) at (12.3, -0.25) {(IV)};
	\end{pgfonlayer}
	\begin{pgfonlayer}{edgelayer}
		\draw (20) to (21);
		\draw (21) to (22);
		\draw (28) to (29);
		\draw (29) to (30);
		\draw (30) to (31);
		\draw (31) to (28);
		\draw (23) to (22);
		\draw (35) to (32);
		\draw (32) to (33);
		\draw (33) to (34);
		\draw (34) to (32);
		\draw (36) to (37);
		\draw (37) to (38);
		\draw (38) to (39);
		\draw (39) to (36);
		\draw (39) to (37);
	\end{pgfonlayer}
\end{tikzpicture}
   \caption{I: Path, II: Square, III: Paw, and IV: Diamond}
    \label{rank 4 diagrams}
\end{figure}

Let $W$ be a rank $4$ Coxeter group. Recall that if the Coxeter graph or the finite diagram of a Coxeter group is disconnected, then it decomposes as a direct product or a free product of parabolic subgroups, respectively. In both cases, computing the automorphism group is straightforward, so we discard these cases and restrict our attention to those for which both the Coxeter graph and the finite diagram are connected. We study the remaining cases according to their finite diagrams. Up to isomorphism, they fall into six classes: star, path, square, paw, diamond, and complete. Since the automorphism groups for complete and star diagrams have already been studied in \cite{CM-07, FHM-06} and \cite{MNP-26}, the study reduces to four cases: the {\bf path}, {\bf square}, {\bf paw}, and {\bf diamond} diagrams (see Fig. \ref{rank 4 diagrams}).

Throughout the remainder of the paper, we fix the symbol $W$ for a rank 4 Coxeter group with Coxeter generating set $S=\{s_1,s_2,s_3,s_4\}$, and use $G$ to denote a general Coxeter group. Since the generators of a Coxeter group are always involutions, we omit the relations $s^2 = 1$, and specify only the remaining defining relations in its presentation. For example, we write $\s_3 = \langle \sigma_1, \sigma_2 \mid (\sigma_1 \sigma_2)^3 = 1\rangle$.



\section{Path Diagram}\label{Path Diagram}

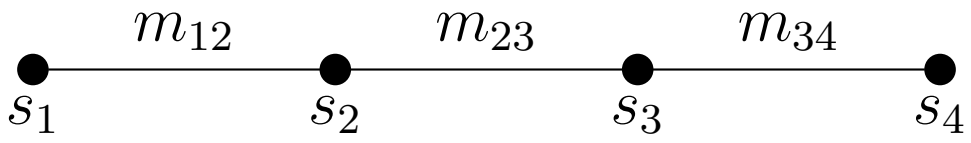
\begin{figure}[ht]
\centering
   \begin{tikzpicture}
	\begin{pgfonlayer}{nodelayer}
		\node [style=new style 0,scale=0.5, color=black] (0) at (0, 0) {};
		\node [style=new style 0,scale=0.5, color=black] (1) at (2, 0) {};
		\node [style=new style 0,scale=0.5, color=black] (2) at (4, 0) {};
		\node [style=new style 0,scale=0.5, color=black] (3) at (6, 0) {};
		\node [style=none] (4) at (1, 0.25) {$m_{12}$};
		\node [style=none] (5) at (3, 0.25) {$m_{23}$};
		\node [style=none] (6) at (5, 0.25) {$m_{34}$};
		\node [style=none] (7) at (0, -0.3) {$s_1$};
		\node [style=none] (8) at (2, -0.3) {$s_2$};
		\node [style=none] (9) at (4, -0.3) {$s_3$};
		\node [style=none] (10) at (6, -0.3) {$s_4$};
	\end{pgfonlayer}
	\begin{pgfonlayer}{edgelayer}
		\draw (0) to (1);
		\draw (1) to (2);
		\draw (2) to (3);
	\end{pgfonlayer}
\end{tikzpicture}
\caption{Path diagram}
\label{Path Figure}
\end{figure}

\noindent Here, we assume that the finite diagram of $W$ is a path (see Fig. \ref{Path Figure}) with the following presentation
$$W\;=\;\langle S\mid (s_1s_2)^{m_{12}}=(s_2s_3)^{m_{23}}=(s_3s_4)^{m_{34}}=1\rangle.$$

\noindent We first set aside the cases in which the automorphisms are already understood. If $(m_{12}, m_{23}, m_{34}) = (2, 2, 2)$, then $W$ is a right-angled Coxeter group. If $m_{23}$ is odd, $W$ also admits a star-shaped Coxeter system via diagram twists (\cite{BMMN-02}) whose automorphisms are completely determined in \cite{MNP-26}. Accordingly, we assume throughout the remainder of this section that $(m_{12},m_{23},m_{34}) \neq (2,2,2)$ and $m_{23}$ is even.
\smallskip

We next introduce some canonical automorphisms of $W$ arising from the structure of its maximal finite subgroups. Note that by Lemma \ref{maximal finite is maximal parabolic} and Lemma \ref{maximal parabolic is maximal finite}, the maximal finite subgroups of $W$ are precisely the conjugates of the standard parabolic subgroups $W_{i,i+1}$ for $i\in \{1,2,3\}$.
\smallskip

\textbf{Diagram Automorphisms.} The only nontrivial automorphism of the path diagram is its reflection, which exists if and only if the end labels are the same, i.e. $m_{12}=m_{34}$. In this case, this reflection gives an involutive automorphism $\sigma$ of $W$ defined by 
$$\sigma:\quad
\begin{aligned}
s_1 &\longleftrightarrow s_4, \\
s_2 &\longleftrightarrow s_3.
\end{aligned}$$

Consequently, $\diag(W) \cong \mathbb{Z}_2$, if $m_{12}=m_{34}$; and $\diag(W)=1$ otherwise.
\smallskip

\begin{lemma}\label{maximal goes to its conjugate - path graph}
Every automorphism of $W$ maps maximal finite parabolic subgroups onto their own conjugates, up to a diagram automorphism.
\end{lemma}

\begin{proof}
Let $\phi \in \Aut (W)$ be an automorphism. By the Lemma \ref{maximals are not conjugate}, $\phi$ permutes the subgroups $W_{i,i+1}$, for $i\in \{1,2,3\}$, up to conjugacy. It is sufficient to show that $\phi$ always maps $W_{2,3}$ to a conjugate of itself. Because, once $\phi(W_{2,3})$ is conjugate to $W_{2,3}$, the remaining two subgroups $W_{1,2}$ and $W_{3,4}$ are permuted among themselves up to conjugacy, so they either already map to conjugates of themselves or can be swapped by the diagram automorphism $\sigma$ (which preserves $W_{2,3}$).

Suppose, for the sake of contradiction, that $\phi(W_{2,3})$ is not conjugate to $W_{2,3}$. Up to a diagram automorphism, we may assume without loss of generality that $\phi(W_{2,3})$ is conjugate to $W_{1,2}$. Then, exactly one of $\phi(W_{1,2})$ and $\phi(W_{3,4})$ is conjugate to $W_{3,4}$.

By Lemma~\ref{intersection of maximal finite subgroups}, both $\phi(s_2)$ and $\phi(s_3)$ are reflections. If $\phi(W_{1,2})$ is conjugate to $W_{3,4}$, then $\phi(s_2) \in \{s_1,s_2\}^W \cap \{s_3,s_4\}^W = \emptyset$; if instead $\phi(W_{3,4})$ is conjugate to $W_{3,4}$, then Lemma~\ref{conjugacy lemma through odd graphs} similarly gives $\phi(s_3) \in \{s_1,s_2\}^W \cap \{s_3,s_4\}^W = \emptyset$. Both cases yield a contradiction, so $\phi(W_{2,3})$ must be conjugate to $W_{2,3}$. This completes the proof.
    \end{proof}

\textbf{Transvections.} We define the maps $\tau_1, \tau_4: S \to W$ as follows $$\tau_1(s_i):= \begin{cases}
s_1s_2, & \text{if } i=1,\\
    s_j, & \text{if } i\neq 1,
\end{cases} \quad \text{and}\quad \tau_4(s_i):= \begin{cases}
s_3s_4, & \text{if } i=4,\\
    s_j, & \text{if } i\neq 4.
\end{cases}$$ The map $\tau_1$ extend to involutive automorphisms of $W$ when $m_{12} = 2$. Similarly, $\tau_4$ extends to involutive automorphisms of $W$ when $m_{34} = 2$. These automorphisms are called {\it transvections}. Let $\T$ be the group generated by the transvections. Then $$\T\cong \begin{cases}
    \mathbb{Z}_2\times \mathbb{Z}_2, & \text{if } m_{12}=m_{34}=2,\\
    \mathbb{Z}_2, & \text{if exactly one of } m_{12} \text{ and } m_{34} \text{ is }2,\\
    1, & \text{if } m_{12}\neq 2\neq m_{34}.
\end{cases}$$
\smallskip

\textbf{Partial Conjugations.} For each index $i \in \{ 1,2,3\}$, and elements $x_i\in W_{i,i+1}$ satisfying $\langle s_{i},s_{i+1}^{x_i}\rangle=W_{i,i+1}$, we define the partial conjugation maps $\delta_{i, x_i}: S\to W$ as \begin{align*}
    \delta_{1,x_1}(s_j):&=\begin{cases}
    s_1, & \text{if } j=1,\\
    s_j^{x_1}, & \text{if } j> 1,
\end{cases}\quad \delta_{2,x_2}(s_j):=\begin{cases}
    s_j, & \text{if } j\leq 2,\\
    s_j^{x_2}, & \text{if } j>2,
\end{cases} \;\\  \delta_{3,x_3}(s_j):&=\begin{cases}
    s_j, & \text{if } j\leq 3,\\
    s_4^{x_3}, & \text{if } j=4.
\end{cases}
\end{align*}
These maps extend to automorphisms of $W$ and are called {\it partial conjugations}. Let $\p$ be the group generated by all the partial conjugations. We first establish a characterization of this group, before proceeding to determine its precise group structure.

\begin{lemma}\label{characterizing lemma for partial conjugations path}
Let $\phi\in \Aut(W)$ such that $\phi(s_1)=s_1$. Then $\phi\in \p$ if and only if there exist elements $x_2\in W_{1,2}$ and $x_3,x_4\in W$ such that $$\phi(s_i)=s_i^{x_i},\quad \text{for all}\quad i\in \{2,3,4\}.$$
\end{lemma}

\begin{proof}
The forward implication follows immediately from the construction of $\p.$ 

For the converse, let $\phi$ be an automorphism satisfying the given hypothesis. Then, by Lemma \ref{maximal goes to its conjugate - path graph}, we have $\phi(W_{1,2})=W_{1,2}\;\text{ and }\; \phi(W_{i,i+1})=W_{i,i+1}^{w_i},$ for some $w_i\in W, \;i\in \{2,3\}$. It follows that $x_is_ix_i^{-1}=w_2x_i's_ix_i'^{-1}w_2^{-1}$ and $x_js_jx_j^{-1}=w_3x_j''s_jx_j''^{-1}w_3^{-1}$, for some $x_i'\in W_{2,3}$ and $x_j''\in W_{3,4}$, for $i\in\{2,3\}$ and $j\in \{3,4\}$. This implies that $x_i^{-1}w_2x_i':=c_i\in \C_W(s_i)$ and $x_j^{-1}w_3x_j'':=c_j'\in \C_W(s_j)$. By Lemma \ref{centralizers of the generators}, we get that $\C_W(s_2)\leq \langle s_1,s_2,s_3\rangle$ and $\C_W(s_j)\in \langle s_2,s_3,s_4\rangle$. Applying the inner automorphism $\widehat{c_2^{-1}x_2}$ to $\phi$, we obtain 
\begin{align*}
    c_2^{-1}x_2^{-1}\cdot x_3&=c_2^{-1}x_2^{-1}\cdot w_2x_3'c_3^{-1}=x_2'^{-1}x_3'c_3^{-1}\in \langle s_2,s_3,s_4\rangle,\\
    c_2^{-1}x_2^{-1}\cdot x_4&=c_2^{-1}x_2^{-1}\cdot w_3x_4''c_4'^{-1}=x_2'^{-1}x_3'c_3^{-1}c_3'x_3''^{-1}x_4''c_4'^{-1}\in \langle s_2,s_3,s_4\rangle.
\end{align*}
Consequently, the restriction of the automorphism $\widehat{c_2^{-1}x_2^{-1}}\cdot\phi$ to the parabolic subgroup $\langle s_2,s_3,s_4\rangle$ is surjective onto itself. Hence, the map $s_i\mapsto c_2^{-1}x_2^{-1}x_i \cdot s_i\cdot (c_2^{-1}x_2^{-1}x_i)^{-1}$ for $i\in \{2,3,4\}$ extends to an automorphism of $\langle s_2,s_3,s_4\rangle$. By \cite[Theorem 4.16]{Fr-02}, we get $c_2^{-1}x_2^{-1}x_3:=y_3\in W_{2,3}$ and $y_3^{-1}\cdot c_2^{-1}x_2^{-1}x_4:=y_4\in W_{3,4}$. Then, we have $\widehat{c_2^{-1}x_2^{-1}}\cdot \phi=\delta\cdot  \delta_{2,y_3}\cdot\delta_{3,y_4},$ where $\delta(s_1):= c_2^{-1}x_2^{-1}s_1(c_2^{-1}x_2^{-1})^{-1}$ and $\delta(s_i):= s_i$ for $i\in \{2,3\}$. Again, by \cite[Theorem 4.16]{Fr-02}, we have $c_2\in \C_{\langle s_1,s_2,s_3\rangle}(s_2)\cap \C_{\langle s_1,s_2,s_3\rangle}(s_3)=\langle \Delta_{2,3}\rangle$. Therefore, without loss of generality, we may replace $\widehat{c_2^{-1}x_2^{-1}}$ with $\widehat{x_2^{-1}}$ at the beginning. Thus, we obtain $\phi=(\widehat{x_2}\cdot \delta)\cdot \delta_{3,y_3}\cdot \delta_{4,y_4}=\delta_{2,x_2}\cdot \delta_{3,y_3}\cdot \delta_{4,y_4}\in \p.$
\end{proof}

\begin{lemma}

The group $\p$ of partial automorphisms admits the following decomposition: $\p=\p_1\times \p_2\times \p_3$, where

\begin{align*}
    &\p_1\cong\begin{cases}
    \mathbb{Z}_{m_{12}}^\times, &\text{if $m_{12}=\odd$},\\
    \mathbb{Z}_{m_{12}}^\times\times \mathbb{Z}_2, &\text{if $m_{12}=\even\;$  ($\geq 4$)},\\
    \mathbb{Z}_2, & \text{if } m_{12}=2,
\end{cases} \quad \p_2\cong \begin{cases}
    \mathbb{Z}_{m_{23}}^\times \times \mathbb{Z}_2, & \text{if } m_{23}\neq 2,\\
    \mathbb{Z}_2, & \text{if } m_{23}=2,
\end{cases} \\ &\p_3\cong \mathbb{Z}_{m_{34}}^\times.
\end{align*}
\end{lemma}

\begin{proof}
It is easy to see that $\delta_{i,x_i}$ and $\delta_{i,x_i'}$ commute and also $\delta_{i,x_i}\delta_{i,x_i'}=\delta_{i,\delta_{i,x_i'}(x_i)x_i'}$. Now, let $1\leq i < j \leq 3$. Then, for any $s_k\in S$, we have 
$$\delta_{i,x_i}\delta_{j,x_j}(s_k)= \delta_{j,x_j}\delta_{i,x_i}(s_k)=\begin{cases} s_k, & \text{if } k \leq  i,\\  s_k^{x_i}, & \text{if } i< k\leq j,\\ s_k^{x_ix_j}, & \text{if } j< k \end{cases} $$
These imply that any two partial automorphisms commute and any automorphism $\phi \in \p$ can be realized as a composition of the form $\delta_{1,x_1}\delta_{2,x_2}\delta_{3,x_3}$. For each $l\in \{1,2\}$, consider the subgroup $\p_l$ as follows: \begin{align*}
    \p_1:&=\begin{cases}
    \{\delta_{1,x_1}\mid s_2^{x_1}=s_2(s_1s_2)^{t-1} \text{ for } (t,m_{12})=1\}, & \text{if } m_{12}=\odd,\\
    \{\delta_{1,x_1}\mid s_2^{x_1}=\Delta_{1,2}^{\epsilon}s_2(s_1s_2)^{t-1}\Delta_{1,2}^{\epsilon} \text{ for } (t,m_{12})=1\}, & \text{if } m_{12}=\even\;(\geq 4),\\
    \{\id,\delta_{1,s_1}\},& \text{if }m_{12}=2,
\end{cases} \\ &\cong \begin{cases}
    \mathbb{Z}_{m_{12}}^\times, & \text{if } m_{12}=\odd,\\
    \mathbb{Z}_{m_{12}}^\times\times \mathbb{Z}_2, & \text{if } m_{12}=\even\;(\geq 4),\\
    \mathbb{Z}_2,& \text{if }m_{12}=2,
\end{cases}
\end{align*} and
\begin{align*}
\p_2:&=\begin{cases}
     \{\delta_{2,x_2}\mid s_3^{x_2}=\Delta_{2,3}^{\epsilon}s_3(s_2s_3)^{t-1}\Delta_{2,3}^{\epsilon} \text{ for } (t,m_{23})=1,\}, & \text{if } m_{23}\neq 2,\\
     \{\id,\delta_{2,s_2}\},& \text{if }m_{23}=2,
\end{cases}\\ & \cong \begin{cases}
    \cong \mathbb{Z}_{m_{23}}^\times \times \mathbb{Z}_2, & \text{if } m_{23}\neq 2,\\
    \mathbb{Z}_2,& \text{if }m_{23}=2,
\end{cases}
\end{align*} where $\epsilon\in \{0,1\}$ Lastly, we consider the subgroup $\p_3:=\{\delta_{3,x_3}\mid x_3\in W_{3,4},\;\langle s_3, s_4^{x_3}\rangle =W_{3,4}\} \cong \mathbb{Z}_{m_{34}}^\times$. Then, it follows that $\p_i\cap \p_{j}=1$ and that $\p=\p_1\p_2\p_3$. Consequently, we obtain $\p=\p_1\times \p_2\times\p_3$, thereby completing the proof.
\end{proof}

\begin{thm}\label{automorphism group -path}
    The automorphism group $\Aut(W)$ of $W$ decomposes as $$\Aut(W)=((\Inn(W)\p)\rtimes \T)\rtimes \diag(W),$$ where $\Inn(W)\cap \p=\begin{cases}
            \langle \widehat{s_1}\rangle, & \text{if $m_{12}$ is odd},\\
            \langle \widehat{s_1}\rangle \times \langle \widehat{\Delta_{1,2}}\rangle, & \text{if $m_{12}$ is even}.\end{cases}$
\end{thm}

\begin{proof}
Let $\phi\in \Aut(W)$. By Lemma \ref{maximal goes to its conjugate - path graph}, up to inner and diagram automorphisms, we may assume that $\alpha(W_{1,2})=W_{1,2}$ and $\alpha(W_{i,i+1})=W_{i,i+1}^{w_i}$ for some $w_i\in W$, for $i=2,3$. Further, by Lemma \ref{conjugacy lemma through odd graphs}, the automorphism $\phi$ always maps each of the generators $s_2$ and $s_3$ to a conjugate of itself. Consequently, the remaining generators $s_1$ and $s_4$ must map to conjugates of either themselves or the respective longest elements $s_1s_2$ and $s_3s_4$ of $W_{12}$ and $W_{34}$. The latter possibility occurs when the corresponding labels $m_{12}$ and $m_{34}$ are equal to 2, respectively. Thus, up to inner automorphism, diagram automorphism, and transvections, we may assume that 
$\phi(s_1)=s_1$ and $\phi(s_i)=s_i^{x_i},\;i\in \{2,3,4\},$ where $x_2\in W_{1,2}$ and $x_3,x_4\in W$. By Lemma \ref{characterizing lemma for partial conjugations path}), we have $\phi\in \p$. We henceforth obtain that $\Aut(W)=\langle \Inn(W),\p, \T,\diag(W)\rangle.$ 

Next, we establish the decomposition of $\Aut(W)$. Let, for some $w\in W$, $\widehat{w}\in \Inn(W)\cap \p$. By Lemma \ref{characterizing lemma for partial conjugations path}, any partial conjugation takes $s_2$ to a $W_{1,2}$-conjugate of itself. Then, by Lemma \ref{centralizers of the generators}, we have $$w\in \C_W(s_1)\cap W_{1,2}=\begin{cases}
            \langle s_1\rangle, &\text{if } m_{12} \text{ is odd},\\
            \langle s_1\rangle\times \langle \Delta_{1,2}\rangle, & \text{if $m_{12}$ is even}. 
        \end{cases}$$ Also, for any $w\in \C_W(s_1)\cap W_{1,2}$, we have $\widehat{w}=\delta_{1,w}$. This determines the intersection $\Inn(W)\cap\p$. If $m_{12}=2$, then $\tau_1 \delta_{1,x_1}\tau_1^{-1}=\delta_{1, \tau_1(x_1)}$, and $\tau_1\delta_{i,x_i}\tau_1^{-1}=\delta_{i,x_i}$ for $i\in \{2,3\}$. Also, if $m_{34}=2$, then $\tau_4\delta_{i,x_i}\tau_4^{-1}=\delta_{i,x_i}$ for $i\in \{1,2,3\}$. Hence $\T$ also normalizes $\Inn(W)\p$. Since the inner automorphisms and the partial conjugations both preserve the conjugacy classes of the reflections, we have $\Inn(W)\p \cap \T=1$ and so, $\langle\Inn(W)\p,\T\rangle=(\Inn(W)\p )\rtimes \T$. 

The diagram automorphism $\sigma$ exists only if $m_{12}=m_{34}$. Now, for $1\leq i\leq 3$, we get $$\sigma \delta_{i,x_i}\sigma^{-1}=\begin{cases}
    \widehat{\sigma(x_1)}\cdot \delta_{3, \sigma(x_1)^{-1}}, &\text{if } i=1,\\
    \widehat{\sigma(x_2)}\cdot \delta_{2, \sigma(x_2)^{-1}}, & \text{if } i=2,\\
    \widehat{\sigma(x_3)}\cdot \delta_{1, \sigma(x_3)^{-1}}, & \text{if } i=3.
\end{cases}$$ This shows that $\diag(W)$ normalizes $\Inn(W)\p$. Particularly, if we assume $m_{12}=2=m_{34}$, then transvections $\tau_1$ and $\tau_4$ both exist. Then $\sigma \tau_1 \sigma^{-1}=\tau_4$, i.e., $\diag(W)$ normalizes $\T$. Further, let $\phi \in ((\Inn(W)\p)\rtimes \T) \cap \diag(W)$. Then, for some $\epsilon,\lambda\in \{0,1\}$, we have $\phi \cdot \tau_1^\epsilon \cdot \tau_4 ^\lambda\in \Inn(W)\p$. So, the automorphism $\phi \cdot \tau_1^\epsilon \cdot \tau_4 ^\lambda$ preserves the conjugacy classes of reflections. This happens only if $\phi=\id$ and $\epsilon=\lambda =0$. 
Finally, combining the previous observations, we obtain $\Aut(W)=((\Inn(W)\p)\rtimes \T)\rtimes \diag(W)$.
\end{proof}


\section{Square Diagram}\label{Square Diagram}
\begin{figure}[ht]
    \centering
   \begin{tikzpicture}
	\begin{pgfonlayer}{nodelayer}
		\node [style=new style 0,scale=0.5,color=black] (0) at (0, 2) {};
		\node [style=new style 0,scale=0.5,color=black] (1) at (0, 0) {};
		\node [style=new style 0,scale=0.5,color=black] (2) at (2, 0) {};
		\node [style=new style 0,scale=0.5,color=black] (3) at (2, 2) {};
		\node [style=none] (4) at (0, 2.3) {$s_1$};
		\node [style=none] (5) at (2, 2.3) {$s_2$};
		\node [style=none] (6) at (2, -0.3) {$s_3$};
		\node [style=none] (7) at (0, -0.3) {$s_4$};
		\node [style=none] (8) at (1, 2.25) {$m_{12}$};
		\node [style=none] (9) at (2.45, 1) {$m_{23}$};
		\node [style=none] (10) at (1, -0.25) {$m_{34}$};
		\node [style=none] (11) at (-0.5, 1) {$m_{14}$};
	\end{pgfonlayer}
	\begin{pgfonlayer}{edgelayer}
		\draw (0) to (1);
		\draw (1) to (2);
		\draw (2) to (3);
		\draw (3) to (0);
	\end{pgfonlayer}
\end{tikzpicture}
\caption{Square diagram}
\label{Square Figure}
\end{figure}
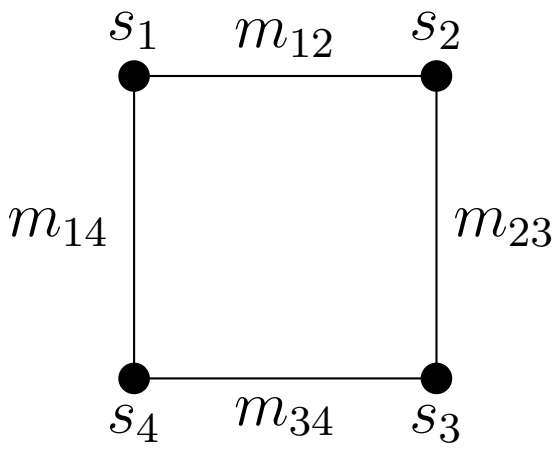

\noindent Let the Coxeter group $W$ admit a square diagram (see Fig. \ref{Square Figure}). Then $W$ admits a presentation of the following form: $$W\; =\;\langle S\mid (s_1s_2)^{m_{12}}=(s_2s_3)^{m_{23}}=(s_3s_4)^{m_{34}}=(s_1s_4)^{m_{14}}=1\rangle,$$ where not all the labels are simultaneously equal to 2.

We recall some results needed for the subsequent analysis. Let $(G,R)$ be any Coxeter system.

\begin{lemma}\cite[Lemma 3.7]{BMMN-02}\label{conjugacy class preservation}
    Let $R'$ be another Coxeter generating set of $G$ such that $R'\subset R^G$. Then $R'^G=R^G$. 
\end{lemma} 

\begin{lemma}\cite[Main Result]{FHM-06}\label{finite continuation}
    Let $g\in G$ be an involution such that the intersection of all maximal finite subgroups of $G$ containing $g$ is $\langle g\rangle$. Then $g\in R^G$. 
\end{lemma}

\begin{lemma}\label{lemma strong rigidity and strong reflection rigidity} The system $(G,R)$ is strongly rigid if and only if $(G,R)$ is strongly reflection rigid and $R^G=R'^G$ for every Coxeter generating set $R'$ of $G$. In particular, if the system $(G,R)$ is strongly reflection rigid, then it is twist rigid.
\end{lemma}

\begin{lemma}\cite[Theorem 2]{HMK-18}\label{equivalence of strong reflection rigidity}
     Let $(G,R)$ be a twist rigid Coxeter system. Then $(G,R)$ is strongly reflection rigid if and only if there exists no generator $r\in R$ such that the standard parabolic subgroup $G_I$, corresponding to the connected component $I$ of $\Gamma_{(G,R)}\setminus r^\infty$ containing $r$, is isomorphic to either $H_3$ or $H_4$ or $I_{2}(m)$ with $m=5$ or $m\geq 7$; and $r^\infty\subseteq (I\setminus \{r\})^\perp$. $($For a description of the Coxeter groups of types $H_3$ and $H_4$, see \cite{Bo-02}.$)$
\end{lemma}

\begin{thm}\label{Automorphism of square}
   The Coxeter system $(W,S)$ is strongly rigid. Consequently, the automorphism group of $W$ is given by $\Aut(W)=\Inn(W)\rtimes \diag(W)$.
\end{thm}
\begin{proof}
 We begin by showing that the system $(W,S)$ is twist rigid. Let $I\subset S$ be such that $(W_I, I)$ is a finite irreducible Coxeter subsystem of $(W, S)$. The maximal finite subgroups of $W$ are precisely the standard parabolic subgroups $W_{1,2},W_{2,3},W_{3,4}$, and $W_{1,4}$, together with their conjugates. So, without loss of generality, we may assume that $I=\{s_1\}$ or $\{s_1,s_2\}$. From Table \ref{Evaluation of Twists of Square} of $(I,J)$ twist pairs, it follows that, for any such choice of $J\subset S$, there is no proper twist. Hence, the system $(W, S)$ is twist rigid.
 
 Now assume $I_1$ denotes the connected component of $\Gamma_{(W,S)}\setminus s_1^\infty$ containing $s_1$. Then the parabolic subgroup $W_{I_1}\cong \mathbb{Z}_2$ if $(m_{12},m_{14})=(2,2)$; otherwise, $W_{I_1}$ is infinite. The same argument extends to all the remaining generators in $S$. Consequently, by Lemma \ref{equivalence of strong reflection rigidity}, the system $(W,S)$ is strongly reflection rigid. 
 
 Lastly, we show that the set of reflections of $W$ is invariant irrespective of the system. For $s_i\in S$, the intersection of all maximal finite subgroups of $W$ containing $s_i$ is precisely the subgroup $\langle s_i\rangle$. Therefore, by Lemma \ref{finite continuation}, $s_i\in S'^W$. Thus, we have $S\subset S'^W$, and consequently, by Lemma \ref{conjugacy class preservation}, we get $S^W=S'^W$. Thus, by Lemma \ref{lemma strong rigidity and strong reflection rigidity}, we conclude that $W$ is a strongly rigid Coxeter group.
\end{proof}

\begin{table}[ht]
\centering
\caption{Evaluation of twists of square diagram}
\label{Evaluation of Twists of Square}
\begin{tabular}{|l|l|l|l|l|}
\hline
$I$       & $I^{\perp}$ & $J$           & $K$         & $J^{\infty}$ \\ \hline \hline
$s_1$     & $\emptyset$ & $s_2$         & $s_3,s_4$   & $s_4$        \\ \hline
$s_1$     & $\emptyset$ & $s_2,s_3$     & $s_4$       & $\emptyset$  \\ \hline
$s_1$     & $\emptyset$ & $s_2,s_3,s_4$ & $\emptyset$ & $\emptyset$  \\ \hline
$s_1$     & $s_2$       & $s_3$         & $s_4$       & $s_1$        \\ \hline
$s_1$     & $s_2$       & $s_4$         & $s_3$       & $s_2$        \\ \hline
$s_1$     & $s_2$       & $s_3,s_4$     & $\emptyset$ & $\emptyset$  \\ \hline
$s_1$     & $s_2,s_4$   & $s_3$         & $\emptyset$ & $s_1$        \\ \hline
$s_1,s_2$ & $\emptyset$ & $s_3$         & $s_4$       & $s_1$        \\ \hline
$s_1,s_2$ & $\emptyset$ & $s_3,s_4$     & $\emptyset$ & $\emptyset$  \\ \hline
\end{tabular}
\end{table}

\section{Paw and Diamond Diagram}\label{Paw and Diamond}

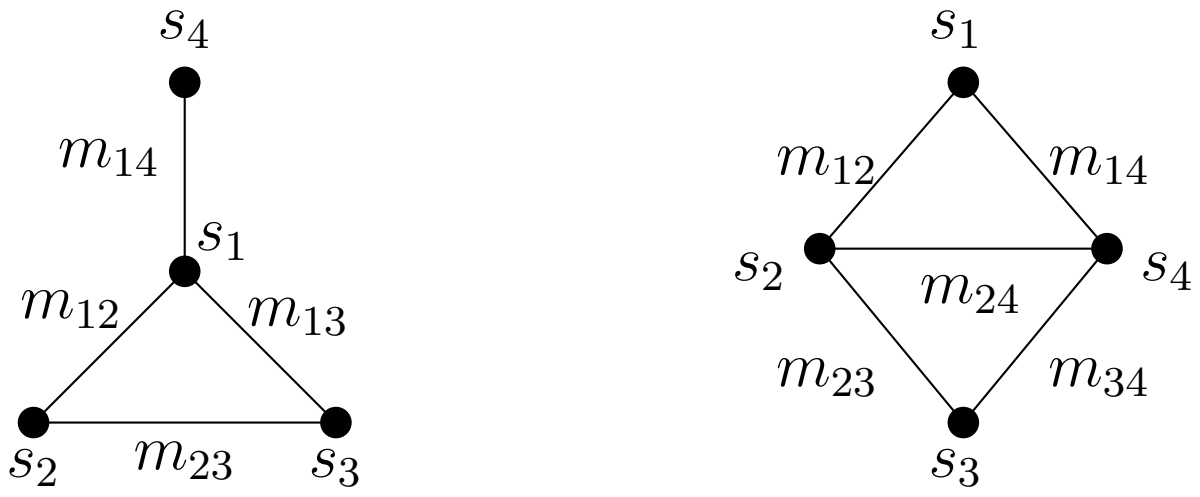
\begin{figure}[ht]
    \centering
    \begin{tikzpicture}
	\begin{pgfonlayer}{nodelayer}
		\node [style=new style 0,color=black,scale=0.5] (0) at (0, 1.25) {};
		\node [style=new style 0,color=black,scale=0.5] (1) at (0, 0) {};
		\node [style=new style 0,color=black,scale=0.5] (2) at (-1, -1) {};
		\node [style=new style 0,color=black,scale=0.5] (3) at (1, -1) {};
		\node [style=new style 0,color=black,scale=0.5] (4) at (5.15, 1.25) {};
		\node [style=new style 0,color=black,scale=0.5] (5) at (4.2, 0+.15) {};
		\node [style=new style 0,color=black,scale=0.5] (6) at (5.15, -1.25+.25) {};
		\node [style=new style 0,color=black,scale=0.5] (7) at (6.1, 0+.15) {};
		\node [style=none] (8) at (0, 1.6) {$s_4$};
		\node [style=none] (9) at (0.25, 0.2) {$s_1$};
		\node [style=none] (10) at (1, -1.3) {$s_3$};
		\node [style=none] (11) at (-1, -1.3) {$s_2$};
		\node [style=none] (12) at (6.5, 0) {$s_4$};
		\node [style=none] (13) at (5.1, -1.3) {$s_3$};
		\node [style=none] (14) at (3.8, 0) {$s_2$};
		\node [style=none] (15) at (5.1, 1.6) {$s_1$};
		\node [style=none] (16) at (-0.5, 0.75) {$m_{14}$};
		\node [style=none] (17) at (-0.75, -0.25) {$m_{12}$};
		\node [style=none] (18) at (0.75, -0.3) {$m_{13}$};
		\node [style=none] (19) at (0, -1.25) {$m_{23}$};
		\node [style=none] (20) at (6.05, 0.7) {$m_{14}$};
		\node [style=none] (21) at (4.25, 0.7) {$m_{12}$};
		\node [style=none] (22) at (4.25, -.7) {$m_{23}$};
		\node [style=none] (23) at (6.05, -0.7) {$m_{34}$};
		\node [style=none] (24) at (5.2, -0.15) {$m_{24}$};
	\end{pgfonlayer}
	\begin{pgfonlayer}{edgelayer}
		\draw (0) to (1);
		\draw (1) to (2);
		\draw (2) to (3);
		\draw (3) to (1);
		\draw (4) to (7);
		\draw (7) to (6);
		\draw (6) to (5);
		\draw (5) to (4);
		\draw (7) to (5);
	\end{pgfonlayer}
\end{tikzpicture}
\caption{Paw and diamond diagram}
\label{Paw Diamond Figure}
\end{figure}

\noindent For this section, we assume that the finite diagram of $W$ is either a paw or a diamond (see Fig. \ref{Paw Diamond Figure}). Their respective presentations are given by
\begin{align*}
\text{\underline{Paw}}:&\; W \;=\; \langle S \mid (s_1s_2)^{m_{12}}=(s_1s_3)^{m_{13}}=1 =(s_2s_3)^{m_{23}}\rangle .\\
\text{\underline{Diamond}}:&\; W \;= \;  \langle S \mid (s_1s_2)^{m_{12}}=(s_2s_3)^{m_{23}}=(s_3s_4)^{m_{34}}=(s_1s_4)^{m_{14}}=(s_2s_4)^{m_{24}}=1 \rangle.
  \end{align*}

  \noindent We can express $W$ as an amalgamated free product $A\ast_C B$, where $A, B,$ and $C$ are parabolic subgroups of $W$ specified as: $$(A,B,C)=\begin{cases}
        (\langle s_1,s_2,s_3\rangle,\; \langle s_1,s_4\rangle,\;\langle s_1 \rangle), & \text{for paw},\\
        (\langle s_1,s_2,s_4\rangle, \; \langle s_2,s_3,s_4\rangle,\; \langle s_2,s_4\rangle), & \text{for diamond}.
    \end{cases}$$ Clearly, $W$ satisfies the $(\ast)$ condition (Definition \ref{the * condition}). By Lemma~\ref{property FA}, neither factor $A$ nor factor $B$ is decomposable, and neither admits $\mathbb{Z}$ as a quotient. Lemma~\ref{automorphisms of amalgams} therefore gives $$\Aut (W)=\Inn(W)\Rpair(W).$$ Since $W$ has trivial center (by Lemma \ref{center of infinite Coxeter group and inner and diagram automorphism intersect trivially}), we have $\Inn(W)\cong W$. It remains to determine the structure $\Rpair(W)$.

\noindent  Note that the free factors $A$ and $B$ are 2-spherical Coxeter groups. In particular, for the Paw diagram, $A, B$, and $C$ are of rank $3$, $2$, and $1$. For the diamond diagram, both $A$ and $B$ are of rank $3$, whereas $C$ is of rank $2$. Consequently, we need to compute the stabilizing automorphisms of Coxeter groups of rank $2$ and 3 that stabilize a generator ({\it reflection stabilizing automorphism}) or a standard parabolic subgroup of rank 2 ({\it rank 2 stabilizing automorphism}). We summarize these data in the tables \ref{table rank one stabilizing automorphisms}, \ref{table rank two stabilizing automorphisms}, and  \ref{Reflection Stabilizing Automorphisms (Finite Rank 2)}.

Next, we discuss a precise criterion for when the group of pair automorphisms $\Pair(W)$ is strictly contained in the group $\Rpair(W)$.

\begin{lemma}\label{paw - reverse pair} Let $W$ be the Coxeter group that admits a paw diagram. The pairing automorphism group $\operatorname{Pair}(W)$ is a proper subgroup of $\operatorname{RPair}(W)$ if and only if $m_{14} = 4k+2$ and either $(m_{12},m_{23},m_{13}) = (2,2,2k+1)$ or $(m_{12},m_{23},m_{13}) = (2k+1,2,2)$ for some positive integer $k$.
\end{lemma}

\begin{proof}
    If the subgroup $\operatorname{RPair}(W)$ strictly contains $\operatorname{Pair}(W)$, then $A \cong B$ as groups. In this scenario, $A$ must be a finite group. Furthermore, $A$ cannot be irreducible, as no finite irreducible rank 3 Coxeter group is dihedral. Consequently, two of the edges in the Coxeter diagram of $A$ must be labeled $2$. This implies that the order of $A$ is divisible by $4$, and its center is isomorphic to $\mathbb{Z}_2$. Hence, the label of the third edge must be an odd integer.

Assume the labels $m_{12}$ and $m_{13}$ are both equal $2$. In that case, $C=A\cap B$ and hence the image of $s_1$ under any automorphism of $W$ must be a reflection. Specifically, under any pair or reverse pair automorphism, $s_1$ maps to itself. Further, the generator $s_4$ must be mapped to an $A$-conjugate of either $s_2$ or $s_3$. However, it implies $B\cong\langle s_1\rangle\times\langle s_i\rangle\cong \mathbb{Z}_2\times \mathbb{Z}_2\ncong A$. This restricts our parameters to the configuration where $m_{14} = 4k+2$ for some integer $k$, and either $(m_{12},m_{23},m_{13}) = (2,2,2k+1)$ or $(m_{12},m_{23},m_{13}) = (2k+1,2,2)$. In these specific cases, $\operatorname{RPair}(W)$ contains an automorphism $\alpha$ defined on the generators as follows: 
$$\alpha(s_1) = s_1;$$$$\alpha(s_2) = \begin{cases}
    s_2 & \text{if } (m_{12},m_{23},m_{13}) = (2,2,2k+1) \\
    s_4s_1s_4 & \text{if } (m_{12},m_{23},m_{13}) = (2k+1,2,2);
\end{cases}$$$$\alpha(s_3) = \begin{cases}
    s_4s_1s_4 & \text{if } (m_{12},m_{23},m_{13}) = (2,2,2k+1) \\
    s_3 & \text{if } (m_{12},m_{23},m_{13}) = (2k+1,2,2);
\end{cases}$$$$\alpha(s_4) = \begin{cases}
     (s_1s_3)^{k+1}s_2 & \text{if } (m_{12},m_{23},m_{13}) = (2,2,2k+1) \\
     (s_1s_2)^{k+1}s_3 & \text{if } (m_{12},m_{23},m_{13}) = (2k+1,2,2).
\end{cases}$$
This completes the proof.
\end{proof}

\begin{remark}\label{no reverse pair in paw}
If $W$ admits a paw diagram with the labels $(m_{12},m_{23},m_{13}) = (2, 2, 2n+1)$ or $ (2n+1, 2, 2)$,  for some positive integer $n$, then $W$ also admits a rank 3 Coxeter system: $\langle s, s_1,s_4\mid (ss_1)^{2(2n+1)}=(s_1s_4)^{m_{14}}=1\rangle$ (by applying pseudo-reflection \cite{Mu-06}). Hence, we omit these particular cases from our consideration. Therefore, whenever the finite diagram is a paw, we may assume that no reverse pairing automorphism exists (by Lemma \ref{paw - reverse pair}).
\end{remark}

\begin{lemma}\label{diamond- reverse pair}
Let $W$ be a Coxeter group that admits a diamond diagram. Then $\Rpair(W)$ contains a reverse pairing automorphism if and only if there is a diagram automorphism mapping $A$ onto $B$.
\end{lemma}

\begin{proof}
    Suppose that there is some non-trivial automorphism $\alpha\in\Rpair(W)\setminus \Pair(W)$. Then $A\cong B$. We now compare the corresponding finite diagrams $\mathcal{V}_A$ and $\mathcal{V}_B$ of $A$ and $B$, respectively, to establish a graphical resemblance between them. Specifically, we have that $\mathcal{V}_A\cong \mathcal{V}_B$ (as graphs) since all Coxeter groups within the class of rank 3 are rigid (due to the rigidity of $2$-spherical Coxeter groups \cite{CM-07, Cox-35, FHM-06}).
    
    For any choices of labels of the system $(W,S)$ such that $(W,S)$ is irreducible, we have the following two scenarios: $(m_{12},m_{14})=(m_{23},m_{34})$ or $(m_{34},m_{23})$. In the former case, we have the reflection over the edge $\{s_2,s_4\}$. In the latter case, we have a $180^{\circ}$ rotation of the diagram $\mathcal{V}_{(W,S)}$. So, the existence of such a diagram automorphism (say $\gamma$) of $W$ is established. Then, the involutive map $\gamma$ is defined on the generators as follows:

    \begin{enumerate}
        \item[(i)] When $(m_{12},m_{14})=(m_{23},m_{34})$: $\gamma (s_1)=s_3,$ $\gamma (s_i)=s_i$ for $i\in \{2,4\}$. 
        \item[(ii)] When $(m_{12},m_{14})=(m_{34},m_{23})$: $\gamma (s_1)=s_3$, $\gamma(s_2)=s_4$.
    \end{enumerate}

\noindent The converse direction follows immediately. This completes the proof.
\end{proof}

\begin{lemma} The intersection of the group of inner automorphisms and the group of pairing and reverse pairing automorphisms is given by 
    $\operatorname{Inn}(W) \cap \operatorname{RPair}(W) = \operatorname{Inn}_{C}(W)$, where $\Inn_C(W)\cong C$.
\end{lemma}
\begin{proof}
    If $\Rpair(W)=\Pair(W)$, then by Lemma \ref{structure of pair automorphisms}, the result follows. In the remaining cases, by Remark \ref{no reverse pair in paw}, the group $W$ corresponds to a diamond diagram. Now, assume that $A\cong B$ and $\Pair(W)\lneq\Rpair(W)$ such that for some inner automorphism $\widehat{w}$ of $W$, we have $\widehat{w}(A)=B$ and vice versa. We know that automorphisms preserve the collection of maximal finite subgroups. So $\widehat{w}$ also maps a maximal finite subgroup (contained in $A$) of $W$ to a conjugate of another maximal finite subgroup (contained in $B$) of $W$. This directly contradicts Lemma \ref{maximals are not conjugate}. Hence $\Inn(W) \cap \Rpair(W)$ = $\Inn(W) \cap \Pair(W)=\Inn_C(W)$ (by Lemma \ref{structure of pair automorphisms}).
\end{proof}

By Lemma \ref{structure of pair automorphisms} and Remark \ref{no reverse pair in paw}, we derive the following description of the automorphism group $W$ for the paw diagram.

\begin{thm}
    Let $W$ be a Coxeter group whose finite diagram is a paw. Then $$\Aut(W)=\Inn(W)(\Aut_C(A)\times \Aut_C(B)),$$ where the description of $\Aut_C(A)$ and $\Aut_C(B)$ follow from the tables \ref{table rank one stabilizing automorphisms} and \ref{Reflection Stabilizing Automorphisms (Finite Rank 2)}. 
\end{thm}
By Lemma \ref{structures of Rpair automorphisms} and  Lemma \ref{diamond- reverse pair}, the automorphism group of $W$ for the diamond diagram is obtained in the following theorem.
\begin{thm}\label{Automorphism of diamond}
    Let $W$ be a Coxeter group whose finite diagram is a diamond. Then $$\Aut(W)=(\Inn(W)(\Aut_C(A)\times_{\Aut(C)}\Aut_C(B)))\rtimes \langle \gamma\rangle,$$ where the automorphism $\gamma$ is non-trivial only when $(m_{12},m_{14})=(m_{23},m_{34})$ or $(m_{34},m_{23})$. In that case, $\gamma$ is a diagram automorphism as described in Lemma \ref{diamond- reverse pair}. Further, the structural description of the fibre product is determined from Lemma \ref{lemma for rank two stabilizing automorphisms for rank three infinite} and tables \ref{table rank two stabilizing automorphisms}, \ref{fibre product computations}, and \ref{infinite_case_computations}.
\end{thm}


\appendix


\section{Stabilizing Automorphisms of Coxeter groups of Rank 2 \& 3}\label{Stabilizing automorphisms}

\noindent In this section, we provide an explicit description of the group of automorphisms stabilizing the proper parabolic subgroups of $2$-spherical Coxeter groups of ranks 2 and 3. Note that $2$-spherical Coxeter groups of rank $2$ are finite, which is either $A_1\times A_1$ or $I_2(m)$ for $m\geq 3$. The $2$-spherical rank 3 case comprises both finite and infinite Coxeter groups, where the finite cases fall into $5$ isomorphism families, namely:
 \begin{center}
{     
\begin{enumerate}
    \item[] \hspace*{0mm} $A_1\times A_1\times A_1:$ \quad $(s_is_j)^2=1,$ $1\leq i\neq j\leq 3$;
    \item[] \hspace*{4mm} $I_2(m)\times A_1:$ \quad $(s_1s_2)^m=1=(s_1s_3)^2=(s_2s_3)^2$, $m\geq 3$;
    \item[] \hspace*{16mm}  $A_3:$ \quad $(s_1s_2)^3=(s_2s_3)^3=1=(s_1s_3)^2$;
    \item[] \hspace*{16.2mm} $B_3:$ \quad $(s_1s_2)^4=1=(s_2s_3)^3=(s_1s_3)^2$;
\item[] \hspace*{15.7mm} $H_3:$ \quad $(s_1s_2)^5=1=(s_2s_3)^3=(s_1s_3)^2$.
\end{enumerate}}
 \end{center}

\noindent The groups $A_1,A_3,B_3,H_3,$ and $I_2(m)$ follow the classification adopted by Bourbaki \cite[Theorem 1, $\S$4.1]{Bo-02}, where $A_1\cong \mathbb{Z}_2,\; A_3\cong S_4,$ and $I_2(m)\cong \D_{2m}$.
\subsection{Rank 3}
Let $G = \langle s_1, s_2, s_3 \mid (s_i s_j)^{m_{ij}} = 1 \text{ for } 1 \le i < j \le 3\rangle$ be a Coxeter group of rank $3$. We compute the stabilizing automorphisms of $G$ in two separate cases, depending on whether $G$ is finite or infinite. In each case, we provide the canonical restriction homomorphisms from the group $\Aut_H(G)$ of stabilizing automorphisms to the automorphism group $\Aut(H)$ of the rank 2 parabolic subgroup $H$. These computations facilitate the identification of the fibre products appearing in Theorem \ref{Automorphism of diamond}.

In certain cases, the generator $s_2$ or $s_3$ is the image of $s_1$ under an inner or diagram automorphism $\varphi$. In these cases, the automorphisms stabilizing $s_2$ (or $s_3$) are obtained from stabilizing automorphisms of $s_1$ by conjugation: if $\alpha$ stabilizes $s_1$, then $\varphi \alpha \varphi^{-1}$ stabilizes $\varphi(s_1)$, and every automorphism stabilizing $\varphi(s_1)$ arises in this way. The stabilizers of the remaining generators are therefore conjugates of the stabilizer of $s_1$. Similarly, the automorphisms stabilizing the remaining rank $2$ standard parabolic subgroups are classified by conjugating with the appropriate diagram automorphisms.
\smallskip

 \textbf{Finite Case.} Let $G$ be finite. We have summarized the explicit description of generating stabilizing automorphisms for the rank 3 finite types in the tabular data (See Table \ref{table rank one stabilizing automorphisms} and \ref{table rank two stabilizing automorphisms}). 

\begin{table}[ht]
\centering
\caption{Reflection stabilizing automorphisms (Rank 3 \& Finite)}
\label{table rank one stabilizing automorphisms}
\begin{tabular}{ccl}
\hline
\multicolumn{1}{|c|}{Type ($G$)}                                                                & \multicolumn{1}{c|}{\begin{tabular}[c]{@{}c@{}}Structure of $\Aut_{s_1}(G)$\end{tabular}} & \multicolumn{1}{c|}{Stabilizing  Automorphisms}                                                                                       \\ \hline
\multicolumn{1}{|c|}{$A_1^3$}                                                             & \multicolumn{1}{c|}{$\s_4$}                                                                  & \multicolumn{1}{l|}{\begin{tabular}[c]{@{}l@{}}$s_i\mapsto s_1^{\epsilon_i}\mu(s_i)$ for $i\in \{2,3\}$;\\ where $\mu\in \Aut(G_{2,3})$; $\epsilon_i\in \{0,1\}$.\end{tabular}} \\ \hline
\multicolumn{1}{|c|}{\begin{tabular}[c]{@{}c@{}}$I_2(m)$ $\times$ $A_1$\end{tabular}} & \multicolumn{1}{c|}{$\Aut(\mathbb{Z}_m\times \mathbb{Z}_2)$}                                & \multicolumn{1}{l|}{\begin{tabular}[c]{@{}l@{}}$\begin{cases}s_2\mapsto s_1 \alpha(s_1s_2)\\ s_3\mapsto \alpha(s_3),\end{cases}$\\  where $\alpha\in \Aut(\langle s_1s_2, s_3\rangle)$.\end{tabular} }                                                                                                                                                       \\ \hline
\multicolumn{1}{|c|}{\begin{tabular}[c]{@{}l@{}}$A_3$\end{tabular}}                                                               & \multicolumn{1}{c|}{$\mathbb{Z}_2^2$}                                                       & \multicolumn{1}{l|}{$\widehat{s_1}, \widehat{s_3}$.}                                                                                                                           \\ \hline
\multicolumn{1}{|c|}{$B_3$}                                                               & \multicolumn{1}{c|}{$\D_8\times \mathbb{Z}_2$}                                               & \multicolumn{1}{l|}{$\widehat{s_1},\widehat{s_3},\widehat{s_2s_1s_2}$.}                                                                                                        \\ \hline
\multicolumn{1}{|c|}{$H_3$}                                                               & \multicolumn{1}{c|}{$\D_8$}                                                                  & \multicolumn{1}{l|}{\begin{tabular}[c]{@{}l@{}}$\widehat{s_1},\widehat{s_3}, s_i\mapsto ts_it^{-1}$ for $i\in \{2.3\}$;\\ where $t=s_2s_3(s_1s_2)^2$.\end{tabular}}            \\ \hline
\multicolumn{1}{l}{}                                                                      & \multicolumn{1}{l}{}                                                                        &                                                                                                                                                                                \\ \hline
\multicolumn{1}{|c|}{Type ($G$)}                                                                & \multicolumn{1}{c|}{\begin{tabular}[c]{@{}c@{}}Structure of $\Aut_{s_3}(G)$\end{tabular}} & \multicolumn{1}{c|}{\begin{tabular}[c]{@{}c@{}}Stabilizing Automorphisms\end{tabular}}                                                                                       \\ \hline
\multicolumn{1}{|c|}{\begin{tabular}[c]{@{}c@{}}$I_2(m)$ $\times$ $A_1$\end{tabular}} & \multicolumn{1}{c|}{\begin{tabular}[c]{@{}l@{}}$\begin{cases}(\mathbb{Z}_m\times \mathbb{Z}_2)\rtimes \mathbb{Z}_m^\times, & \text{if } m \text{ odd,}\\ (\mathbb{Z}_m\times \mathbb{Z}_2)\rtimes (\mathbb{Z}_m^\times \times \mathbb{Z}_2), & \text{if } m \text{ even.}\end{cases}$\end{tabular}}                                                                    & \multicolumn{1}{l|}{\begin{tabular}[c]{@{}l@{}}$\begin{cases}s_1\mapsto ws_1\\ s_2\mapsto ws_1(s_1s_2)^{l-1}s_3^\epsilon;\end{cases}$\\ where $w\in \langle s_1s_2,s_3\rangle$; $(l,m)=1$,\\ and 
$\;\epsilon\in\{0,1\}$.\end{tabular}}                                                                                                                                                       \\ \hline
\multicolumn{1}{|c|}{$B_3$}                                                               & \multicolumn{1}{c|}{$\mathbb{Z}_2^2$}                                                       & \multicolumn{1}{l|}{$\widehat{s_1},\widehat{s_3}$.}                                                                                                                            \\ \hline
\end{tabular}

\end{table}

\newpage

\begin{table}[ht]
\centering
\caption{Rank 2 stabilizing automorphisms (Rank 3 \& Finite)}
\label{table rank two stabilizing automorphisms}
\begin{tabular}{ccl}
\hline
\multicolumn{1}{|c|}{Type ($G$)}                                                                & \multicolumn{1}{c|}{Structure of $\Aut_{G_{1,2}}(G)$}      & \multicolumn{1}{c|}{Stabilizing Automorphisms}                                                                                                                                                                              \\ \hline
\multicolumn{1}{|c|}{$A_1^3$}                                                             & \multicolumn{1}{c|}{$\s_4$}                                & \multicolumn{1}{l|}{\begin{tabular}[c]{@{}l@{}} $\begin{cases}s_i\mapsto \mu(s_i) &\text{ for } i\in\{1,2\},\\ s_3\mapsto s_1^\epsilon s_2^\lambda s_3,&\text{ for }\epsilon,\lambda\in \{0,1\}; \end{cases}$ \\ where $\mu\in \Aut(G_{1,2})$.\end{tabular}}                                                                                                                                                                                                   \\ \hline
\multicolumn{1}{|c|}{\begin{tabular}[c]{@{}c@{}}$I_2(m)$ $\times$ $A_1$\end{tabular}} & \multicolumn{1}{c|}{\begin{tabular}[c]{@{}l@{}}$\begin{cases}\mathbb{Z}_m\rtimes \mathbb{Z}_m^\times, & \text{if } m \text{ is odd},\\ (\mathbb{Z}_m\rtimes \mathbb{Z}_m^{\times})\times \mathbb{Z}_2, & \text{if } m \text{ is even}. \end{cases}$\end{tabular}}                                & \multicolumn{1}{l|}{\begin{tabular}[c]{@{}l@{}}$\begin{cases}s_1\mapsto (s_1s_2)^is_1\\ s_2\mapsto (s_1s_2)^is_1(s_1s_2)^{l-1}\\ s_3\mapsto s_3 \Delta_{1,2}^\epsilon, \text{ for } \epsilon \in \{0,1\};\end{cases}$\\  where $1\leq i \leq m$ and $(l,m)=1$.\end{tabular}}                                                                                                                                                                                                    \\ \hline
\multicolumn{1}{|c|}{$A_3$}                                                               & \multicolumn{1}{c|}{$\s_3$}                                & \multicolumn{1}{l|}{$\widehat{s_1}, \widehat{s_2}$.}                                                                                                                                                                        \\ \hline
\multicolumn{1}{|c|}{$B_3$}                                                               & \multicolumn{1}{c|}{$\D_8$}                                & \multicolumn{1}{l|}{$\widehat{s_1},\widehat{s_2}$.}                                                                                                                                                                         \\ \hline
\multicolumn{1}{|c|}{$H_3$}                                                               & \multicolumn{1}{c|}{$\mathbb{Z}_5\rtimes \mathbb{Z}_4$}   & \multicolumn{1}{l|}{\begin{tabular}[c]{@{}l@{}}$\widehat{s_1},\widehat{s_2}, \widehat{\Delta_{1,2}s_3\Delta_{1,2}}\cdot \gamma$,\\ where $\gamma(s_1)=s_1s_3\Delta_G$, $\gamma(s_i)=s_i$,\\ for $i\in \{2,3\}$.\end{tabular}} \\ \hline
\multicolumn{1}{l}{}                                                                      & \multicolumn{1}{l}{}                                      &                                                                                                                                                                                                                             \\ \hline
\multicolumn{1}{|c|}{Type ($G$)}                                                                & \multicolumn{1}{c|}{Structure of $\Aut_{G_{1,3}}(G)$}      & \multicolumn{1}{c|}{Stabilizing Automorphisms}                                                                                                                                                                              \\ \hline
\multicolumn{1}{|c|}{\begin{tabular}[c]{@{}c@{}}$I_2(m)$ $\times$ $A_1$\end{tabular}} & \multicolumn{1}{c|}{\begin{tabular}[c]{@{}l@{}}$\begin{cases}\mathbb{Z}_2\rtimes \mathbb{Z}_m^\times, & \text{if } m \text{ is odd},\\ \mathbb{Z}_2\times \mathbb{Z}_m^{\times}\times \mathbb{Z}_2, & \text{if } m \text{ is even}. \end{cases}$\end{tabular}}                                & \multicolumn{1}{l|}{\begin{tabular}[c]{@{}l@{}}$\begin{cases}s_1\mapsto s_3^\epsilon s_1\\ s_2\mapsto s_1(s_1s_2)^{l-1}s_3^{\epsilon+\lambda} \\ s_3\mapsto s_3,\end{cases}$\\ where $(l,m)=1;\; \epsilon,\lambda \in \{0,1\}$.\end{tabular}}                                                                                                                                                                                                  \\ \hline
\multicolumn{1}{|c|}{$A_3$}                                                               & \multicolumn{1}{c|}{$\D_8$}                                & \multicolumn{1}{l|}{$\widehat{s_1}, \widehat{s_3}, \widehat{s_2s_3s_2s_1s_2s_3}$.}                                                                                                                                          \\ \hline
\multicolumn{1}{|c|}{$B_3$}                                                               & \multicolumn{1}{c|}{$\D_8$}                                & \multicolumn{1}{l|}{\begin{tabular}[c]{@{}l@{}}$\widehat{s_1},\widehat{s_3}, \widehat{s_2s_1s_2}\cdot \theta$;\\ where $\theta(s_1)=s_1,$ $\theta(s_i)=s_i \Delta_G$,\\ for $i\in \{2,3\}$.\end{tabular}}                   \\ \hline
\multicolumn{1}{|c|}{$H_3$}                                                               & \multicolumn{1}{c|}{$\D_8$}                                & \multicolumn{1}{l|}{\begin{tabular}[c]{@{}l@{}}$\widehat{s_1},\widehat{s_3}, \widehat{(s_2s_1)^2s_3s_2}\cdot \gamma$; \\ where $\gamma(s_1)=s_1s_3\Delta_G,$ $\gamma(s_i)=s_i$,\\ for $i\in \{2,3\}$.\end{tabular}}         \\ \hline
\multicolumn{1}{l}{}                                                                      & \multicolumn{1}{l}{}                                      &                                                                                                                                                                                                                             \\ \hline
\multicolumn{1}{|c|}{Type ($G$)}                                                                & \multicolumn{1}{c|}{Structure of $\Aut_{G_{2,3}}(G)$}      & \multicolumn{1}{c|}{Stabilizing Automorphisms}                                                                                                                                                                              \\ \hline
\multicolumn{1}{|c|}{$B_3$}                                                               & \multicolumn{1}{c|}{$\s_3$}                                & \multicolumn{1}{l|}{$\widehat{s_2},\widehat{s_3}$.}                                                                                                                                                                         \\ \hline
\multicolumn{1}{|c|}{$H_3$}                                                               & \multicolumn{1}{c|}{$\s_3\times \mathbb{Z}_2\cong \D_{12}$} & \multicolumn{1}{l|}{\begin{tabular}[c]{@{}l@{}}$\widehat{s_2},\widehat{s_3},\gamma$, where $\gamma(s_1)=s_1s_3\Delta_G$,\\ $\gamma(s_i)=s_i$, for $i\in\{2,3\}$.
\end{tabular}}                                                                                                                                                                  \\ \hline
\end{tabular}

\end{table}

 \noindent Lastly, for $H\in \{G_{12},G_{23},G_{13}\}$, the restriction homomorphisms $\Aut_{H}(G)\to \Aut(H)$ are described case by case in Table \ref{fibre product computations}.

 \begin{table}[ht]
\centering
\caption{Restriction maps from stabilizers (Finite case)}
\label{fibre product computations}
\begin{tabular}{|c|l|l|}
\hline
Type ($G$)                          & \multicolumn{1}{c|}{Structure}                                                                                                                                                                                                                                                & \multicolumn{1}{c|}{\begin{tabular}[c]{@{}c@{}}Restriction map \end{tabular}}                                                                                                                       \\ \hline
$A_1^3$                             & $\Aut_{G_{1,2}}(G)\cong \s_4$, $\Aut(G_{1,2}) \cong \s_3.$                                                                                                                                                                                                                                           & \begin{tabular}[c]{@{}l@{}}$\s_4 \to \s_3$\\ $(\mu,\epsilon,\lambda) \mapsto \mu$.\end{tabular}                                    \\ \hline
\begin{tabular}[c]{@{}c@{}}$I_2(m)$ $\times$$A_1$\end{tabular} & \begin{tabular}[c]{@{}l@{}}$\Aut_{G_{1,2}}(G)$\\ $\cong\begin{cases}\mathbb{Z}_m\rtimes \mathbb{Z}_m^\times, & \text{if } m \text{ is odd},\\ (\mathbb{Z}_m\rtimes \mathbb{Z}_m^{\times})\times \mathbb{Z}_2, & \text{if } m \text{ is even}, \end{cases}$ \vspace*{2mm}\\ $\Aut(G_{1,2})\cong \mathbb{Z}_m\rtimes \mathbb{Z}_m^\times$.\end{tabular} & 
\begin{tabular}[c]{@{}l@{}}Odd $m$:  \\
$\mathbb{Z}_m\rtimes \mathbb{Z}_m^\times \to \mathbb{Z}_m\rtimes \mathbb{Z}_m^\times$  \\
$(i,l)\mapsto (i,l)$.

\vspace*{1mm}\\

Even $m$:\\
$(\mathbb{Z}_m\rtimes \mathbb{Z}_m^{\times})\times \mathbb{Z}_2 \to \mathbb{Z}_m\rtimes \mathbb{Z}_m^\times$ \\
$(i,l,\epsilon)\mapsto (i,l)$.
\end{tabular} \\ \cline{2-3} 
                                    & \begin{tabular}[c]{@{}l@{}}$\Aut_{G_{1,3}}(G)$ \\$\cong\begin{cases}\mathbb{Z}_2\times \mathbb{Z}_m^\times, & \text{if } m \text{ is odd},\\ \mathbb{Z}_2\times \mathbb{Z}_m^{\times}\times \mathbb{Z}_2, & \text{if } m \text{ is even}, \end{cases}$\vspace*{2mm}\\  $\Aut(G_{1,3})\cong \s_3$.\end{tabular} & \begin{tabular}[c]{@{}l@{}}Odd $m$: $\mathbb{Z}_2\times \mathbb{Z}_m^\times \to \s_3$,\\
                                    $(\epsilon,l) \mapsto (1\;3)^\epsilon$.

                                    \vspace*{1mm}\\
                                    Even $m$: $\mathbb{Z}_2\times \mathbb{Z}_m^{\times}\times \mathbb{Z}_2 \to \s_3$ \\ $(\epsilon,l,\lambda) \mapsto (1\;3)^\epsilon$.\end{tabular}    \\ \hline
\multirow{2}{*}{$A_3$}              & \begin{tabular}[c]{@{}l@{}}
 $\Aut_{G_{1,2}}(G)=G_{1,2}\cong \s_3$, \vspace*{2mm}\\ $\Aut(G_{1,2})\cong \mathbb{Z}_3\rtimes \mathbb{Z}_2.$
\end{tabular}                                                                                                                                                                                                                                    & \begin{tabular}[c]{@{}l@{}}$\s_3\rightarrow \mathbb{Z}_3\rtimes \mathbb{Z}_2$ (Isomorphism) \\ $\widehat{s_1}\mapsto (0,1) \text{ and } \widehat{s_2}\mapsto(2,1)$. \end{tabular}                                                                                                                                                   \\ \cline{2-3} 
                                    & $\Aut_{G_{1,3}}(G)\cong \D_8$, $\Aut(G_{1,3})\cong \s_3.$                                                                                                                                                                                                                                           & \begin{tabular}[c]{@{}l@{}}$\D_8 \to \s_3$\\ $\widehat{s_1}\mapsto 1,\widehat{s_3}\mapsto 1,$\\$\widehat{s_2s_3s_2s_1s_2s_3}\mapsto (1\;2)$.\end{tabular}                                                                                                                      \\ \hline
\multirow{3}{*}{$B_3$}              & $\Aut_{G_{1,2}}(G)\cong \D_8$, $\Aut(G_{1,2})\cong \mathbb{Z}_4\rtimes \mathbb{Z}_2.$                                                                                                                                                                                                                                           & \begin{tabular}[c]{@{}l@{}}$\D_8 \to \mathbb{Z}_4\rtimes \mathbb{Z}_2$ (Isomorphism)\\
$\widehat{s_1}\mapsto(0,1),\widehat{s_2}\mapsto(1,1).$.\end{tabular}                                                                                                                    \\ \cline{2-3} 
                                    & $\Aut_{G_{2,3}}(G)\cong \s_3$, $\Aut(G_{2,3})\cong \mathbb{Z}_3\rtimes\mathbb{Z}_2.$                                                                                                                                                                                                                                           & \begin{tabular}[c]{@{}l@{}}$\s_3 \to \mathbb{Z}_3\rtimes\mathbb{Z}_2$ (Isomorphism)\\
                                    $\widehat{s_2}\mapsto(0,1), \widehat{s_3}\mapsto(2,1)$. \end{tabular}                                                                                                                                                \\ \cline{2-3} 
                                    & $\Aut_{G_{1,3}}(G)\cong \D_8$, $\Aut(G_{1,3})\cong \s_3.$                                                                                                                                                                                                                                           & \begin{tabular}[c]{@{}l@{}}$\D_8 \to \s_3$\\ $\widehat{s_1}\mapsto 1,\widehat{s_3}\mapsto 1,$ \\ $\widehat{s_2s_1s_2}\cdot\theta\mapsto(1\,3).$\end{tabular}                                                                                                                       \\ \hline
\multirow{5}{*}{$H_3$}              & \begin{tabular}[c]{@{}l@{}} 
$\Aut_{G_{1,2}}(G)\cong \mathbb{Z}_5\rtimes \mathbb{Z}_4$, \vspace*{2mm}\\ $\Aut(G_{1,2})\cong \mathbb{Z}_5\rtimes \mathbb{Z}_4.$  \end{tabular}                                                                                                                                                                                                            & \begin{tabular}[c]{@{}l@{}}$\mathbb{Z}_5\rtimes \mathbb{Z}_4 \to \mathbb{Z}_5\rtimes \mathbb{Z}_4$ \\
(Isomorphism)\\
$\widehat{s_1}\mapsto (0,3),\widehat{s_2}\mapsto(2,3),$\\
$\widehat{\Delta_{1,2}s_3\Delta_{1,2}}\cdot\gamma\mapsto(4,1)$.\end{tabular}                                                                                                                                            \\ \cline{2-3} 
                                    & \begin{tabular}[c]{@{}l@{}}
                                    $\Aut_{G_{2,3}}(G)\cong \s_3\times \mathbb{Z}_2\cong \D_{12}$,\vspace*{1mm}\\
                                    $\Aut(G_{2,3})\cong \mathbb{Z}_3\rtimes\mathbb{Z}_2.$\end{tabular}                                                                                                                                                                                                            & \begin{tabular}[c]{@{}l@{}}$\s_3\times \mathbb{Z}_2 \to \s_3$\\ $\widehat{s_2}\mapsto (0,1),\widehat{s_3}\mapsto(2,1), \gamma\mapsto1$.\end{tabular}                                                                                                                                           \\ \cline{2-3} 
                                    & $\Aut_{G_{1,3}}(G)\cong \D_8$, $\Aut(G_{1,3})\cong \s_3.$                                                                                                                                                                                                                                           & \begin{tabular}[c]{@{}l@{}}$\D_8 \to \s_3$\\  $\widehat{s_1}\mapsto 1,\widehat{s_3}\mapsto 1$, \\$\widehat{(s_2s_1)^2s_3s_2}\cdot\gamma\mapsto(1\,2)$.\end{tabular}                                                                                           \\ \hline
\end{tabular}
\end{table}
\newpage

\newpage

\textbf{Infinite Case.}
Now, we assume $G$ to be infinite. The group $\Aut_{s_1}(G)$ of automorphisms that stabilize $\langle s_1\rangle$ is given in Table \ref{Rank 3 Non-inner Reflection-stablizing Automorphisms -infinite}.

\begin{table}[ht]
 \caption{The group $\Aut_{s_1}(G)$ of reflection stabilizing automorphisms (Rank 3 \& Infinite)}
 \label{Rank 3 Non-inner Reflection-stablizing Automorphisms -infinite}
\begin{tabular}{|l|l|}
\hline
\multicolumn{1}{|c|}{Labels}                                                  & \multicolumn{1}{c|}{$\Aut_{s_1}(G)$}                      \\ \hline
\begin{tabular}[c]{@{}l@{}}$m_{12}\neq m_{23}\neq m_{13}$, $m_{12}\neq m_{13}$.\end{tabular} & $\Inn_{\C_G(s_1)}(G)$                      \\ \hline
\begin{tabular}[c]{@{}l@{}}$m_{12},m_{23},m_{13}=\even$, $m_{12}\neq m_{13}$.\end{tabular} & $\Inn_{\C_G(s_1)}(G)$                      \\ \hline

$m_{12}=m_{13}\neq m_{23}$.                                                               & $\Inn_{\C_G(s_1)}(G)\rtimes \langle\gamma_{23}\rangle$                                           \\ \hline
\begin{tabular}[c]{@{}l@{}}$m_{12}=m_{23}=\odd$,                                     $m_{12}\neq m_{13}\neq m_{23}$.  \end{tabular}                  & $\Inn_{\C_G(s_1)}(G)\rtimes \langle\widehat{\Delta_{1,2}}\widehat{\Delta_{2,3}}\gamma_{13}\rangle$ \\ \hline
\begin{tabular}[c]{@{}l@{}}$m_{13}=m_{23}=\odd$,  $m_{13}\neq m_{12}\neq m_{23}$.\end{tabular}                                                          & $\Inn_{\C_G(s_1)}(G)\rtimes \langle \widehat{\Delta_{1,3}}\widehat{\Delta_{2,3}}\gamma_{12}\rangle$ \\ \hline
\begin{tabular}[c]{@{}l@{}}$m_{13}=m_{23}=\even$, $m_{12}=\odd$.\end{tabular} & $\Inn_{\C_G(s_1)}(G)\rtimes \langle \widehat{\Delta_{1,2}}\gamma_{12}\rangle$                       \\ \hline
\begin{tabular}[c]{@{}l@{}}$m_{12}=m_{23}=\even$, $m_{13}=\odd$.\end{tabular} & $\Inn_{\C_G(s_1)}(G)\rtimes \langle \widehat{\Delta_{1,3}}\gamma_{13}\rangle $                      \\ \hline
\begin{tabular}[c]{@{}l@{}}$m_{12}=m_{23}=m_{13}=\odd$.\end{tabular} & $\Inn_{\C_G(s_1)}(G)\rtimes \langle \gamma_{23}, \widehat{\Delta_{1,2}}\gamma_{12}\rangle $                      \\ \hline
\end{tabular}
\end{table}

 \begin{lemma}\label{lemma for rank two stabilizing automorphisms for rank three infinite}
The group $\Aut_{G_{1,2}}(G)$ of automorphisms that stabilizes $G_{1,2}$ is given by $$\Aut_{G_{1,2}}(G)=\Inn_{G_{1,2}}(G)\rtimes \diag_{s_3}(G).$$
\end{lemma}

In Table \ref{infinite_case_computations}, we present the canonical homomorphism $\Aut_{G_{12}}(G)\to \Aut(G_{12})$ for each diagram type.

\begin{table}[ht]
\centering
\caption{Restriction maps from stabilizers (Infinite case)}
\label{infinite_case_computations}
\begin{tabular}{|c|l|l|}
\hline
\multicolumn{1}{|c|}{Case} & \multicolumn{1}{c|}{Structure} & \multicolumn{1}{c|}{\begin{tabular}[c]{@{}c@{}}Restriction map \end{tabular}} \\ \hline
\multirow{3}{*}{\begin{tabular}[c]{@{}c@{}} $m_{13} = m_{23}$ \end{tabular}} 
& \begin{tabular}[c]{@{}l@{}}$m_{12}$ is odd: \\ $\Aut_{G_{1,2}}(G)\cong \D_{2m_{12}}\rtimes\mathbb{Z}_2$,\\ $\Aut(G_{1,2})\cong \mathbb{Z}_{m_{12}}\rtimes\mathbb{Z}_{m_{12}}^\times$.\end{tabular} & \begin{tabular}[c]{@{}l@{}}$\D_{2m_{12}}\rtimes\mathbb{Z}_2\rightarrow \mathbb{Z}_{m_{12}}\rtimes\mathbb{Z}_{m_{12}}^\times $ \\ $\widehat{s_1}\mapsto(0,m_{12}-1),\widehat{s_2}\mapsto(2,-1)$,\\ $\gamma\mapsto (1,m_{12}-1)$ where $\gamma(s_1)=s_2$.\end{tabular} \\ \cline{2-3} 
& \begin{tabular}[c]{@{}l@{}}$m_{12} > 2$ is even: \\ $\Aut_{G_{1,2}}(G)\cong \D_{m_{12}}\rtimes\mathbb{Z}_2$,\\ $\Aut(G_{1,2})\cong \mathbb{Z}_{m_{12}}\rtimes\mathbb{Z}_{m_{12}}^\times$.\end{tabular} & \begin{tabular}[c]{@{}l@{}}$\D_{m_{12}}\rtimes\mathbb{Z}_2\rightarrow \mathbb{Z}_{m_{12}}\rtimes\mathbb{Z}_{m_{12}}^\times $ \\ $\widehat{s_1}\mapsto(0,m_{12}-1),\widehat{s_2}\mapsto(2,-1)$,\\ $\gamma\mapsto (1,m_{12}-1)$.\end{tabular} \\ \cline{2-3} 
& \begin{tabular}[c]{@{}l@{}}$m_{12} = 2$: \\ $\Aut_{G_{1,2}}(G)\cong (\mathbb{Z}_2\times\mathbb{Z}_2)\rtimes\mathbb{Z}_2$,\\ $\Aut(G_{1,2})\cong \s_3$.\end{tabular} & \begin{tabular}[c]{@{}l@{}}$(\mathbb{Z}_2\times\mathbb{Z}_2)\rtimes\mathbb{Z}_2 \rightarrow \s_3$ \\ $\widehat{s_1}\mapsto 1, \widehat{s_2}\mapsto 1$,\\ $\gamma\mapsto (1\;2)$.\end{tabular} \\ \hline
\multirow{3}{*}{\begin{tabular}[c]{@{}c@{}}$m_{13}\neq m_{23}$\end{tabular}} 
& \begin{tabular}[c]{@{}l@{}}$m_{12}$ is odd: \\ $\Aut_{G_{1,2}}(G)\cong \D_{2m_{12}}$,\\ $\Aut(G_{1,2})\cong \mathbb{Z}_{m_{12}}\rtimes\mathbb{Z}_{m_{12}}^\times$.\end{tabular} & \begin{tabular}[c]{@{}l@{}}$\D_{2m_{12}}\rightarrow \mathbb{Z}_{m_{12}}\rtimes\mathbb{Z}_{m_{12}}^\times $ \\ $\widehat{s_1}\mapsto(0,m_{12}-1),\widehat{s_2}\mapsto(2,-1)$.\end{tabular} \\ \cline{2-3} 
& \begin{tabular}[c]{@{}l@{}}$m_{12} > 2$ is even: \\ $\Aut_{G_{1,2}}(G)\cong \D_{m_{12}}$,\\ $\Aut(G_{1,2})\cong \mathbb{Z}_{m_{12}}\rtimes\mathbb{Z}_{m_{12}}^\times$.\end{tabular} & \begin{tabular}[c]{@{}l@{}}$\D_{m_{12}}\rightarrow \mathbb{Z}_{m_{12}}\rtimes\mathbb{Z}_{m_{12}}^\times $ \\ $\widehat{s_1}\mapsto(0,m_{12}-1),\widehat{s_2}\mapsto(2,-1)$.\end{tabular} \\ \cline{2-3} 
& \begin{tabular}[c]{@{}l@{}}$m_{12} = 2$: \\ $\Aut_{G_{1,2}}(G)\cong \mathbb{Z}_2\times\mathbb{Z}_2$,\\ $\Aut(G_{1,2})\cong \s_3$.\end{tabular} & \begin{tabular}[c]{@{}l@{}}$\mathbb{Z}_2\times\mathbb{Z}_2 \rightarrow \s_3$ \\ $\widehat{s_1}\mapsto 1, \widehat{s_2}\mapsto 1$.\end{tabular} \\ \hline
\end{tabular}
\end{table}

\newpage
\subsection{Rank 2.} 
 Consider a finite Coxeter group $G  = \langle s_1, s_2 \mid (s_1s_2)^m = 1\rangle$  of rank $2$. The group $\operatorname{Aut}_{s_1}(G)$ of automorphisms of $G$ that preserve the subgroup $\langle s_1\rangle$ is described in Table \ref{Reflection Stabilizing Automorphisms (Finite Rank 2)}.

\begin{table}[ht]
\centering
\caption{The group $\Aut_{s_1}(G)$ of reflection stabilizing automorphisms (Rank 2)}
\label{Reflection Stabilizing Automorphisms (Finite Rank 2)}
\begin{tabular}{|c|c|l|}
\hline
Type ($G$)                & \begin{tabular}[c]{@{}c@{}}Structure of $\Aut_{s_1}(G)$\end{tabular} & \multicolumn{1}{c|}{\begin{tabular}[c]{@{}c@{}}Stabilizing Automorphism\end{tabular}} \\ \hline
$A_1^2 $     & $\mathbb{Z}_2$                                                           & $s_2\mapsto s_1s_2$.                                                                     \\ \hline
$I_2(m)$ & $\mathbb{Z}_m^\times$                                                    & $s_2\mapsto s_2(s_1s_2)^{l-1};\; (l,m)=1.$                                              \\ \hline
\end{tabular}

\end{table}


\newpage
\noindent \textbf{Declaration.}
The authors declare that they have no known competing financial interests or personal relationships that could have appeared to influence the work reported in this paper.
\smallskip

\noindent \textbf{Data Availability.}
No data were used for the research described in this article.
\smallskip 

\noindent \textbf{Funding.}
Tushar Kanta Naik acknowledges partial support from \small{ANRF-MATRICS} via the grant ANRF/ARGM/2025/001758/MTR.
\smallskip

\noindent \textbf{Acknowledgements.}
 The first and second authors acknowledge the support of the National Institute of Science Education and Research (NISER), Bhubaneswar, and the Homi Bhabha National Institute (HBNI), Mumbai. The third author acknowledges the support of the Indian Institute of Science (IISc), Bengaluru.


\medskip

\small{\textbf{Addresses}: Arijit Mahato$^{1,2}$, Tushar Kanta Naik$^{1,2}$, A Rameswar Patro$^{3}$.
\smallskip
\begin{itemize}
\item[1.] School of Mathematical Sciences, 
\newline National Institute of Science Education and Research (NISER), Bhubaneswar,
\newline P. O. Jatni, Khurda, Odisha - 752050, India.
\smallskip
\item[2.] Homi Bhabha National Institute (HBNI), 
\newline Training School Complex, Anushakti Nagar,  Mumbai 400094, Maharashtra, India.
\smallskip
\item[3.] Department of Mathematics, Indian Institute of Science (IISc), Bengaluru 560012, India.
\end{itemize}
\smallskip

\textbf{E-mails}: arijit.mahato@niser.ac.in, tushar@niser.ac.in, arameswarpa1@iisc.ac.in.}

\end{document}